\documentclass[11pt,reqno,oneside]{amsart}
\newif\ifwidemargins
\widemarginsfalse

\usepackage[utf8]{inputenc}
\usepackage[T1]{fontenc}

\IfFileExists{fouriernc.sty}{%
  \usepackage{fouriernc}
  \IfFileExists{tgschola.sty}{\usepackage[scale=0.92]{tgschola}}{}%
}{\IfFileExists{lmodern.sty}{\usepackage{lmodern}}{}}

\ifwidemargins
  \usepackage[top=5pc, left=2pc, right=19pc, marginparwidth=15pc, marginparsep=2pc, bottom=5pc]{geometry}
\else
  \usepackage[margin=1.2in]{geometry}
\fi
\usepackage{amsmath,amsthm,amssymb}

\usepackage{graphicx}
\usepackage[dvipsnames]{xcolor}
\usepackage{etoolbox}
\IfFileExists{microtype.sty}{\usepackage{microtype}}{}
\IfFileExists{numprint.sty}{%
  \usepackage{numprint}
  \npthousandsep{,}
}{\newcommand{\numprint}[1]{##1}}

\usepackage{booktabs}
\usepackage{longtable}
\usepackage{array}
\usepackage{calc}

\usepackage[font=footnotesize]{caption}

\IfFileExists{changepage.sty}{\usepackage{changepage}}{%
  \newenvironment{adjustwidth}[2]{%
    \begin{list}{}{\leftmargin=##1\rightmargin=##2}\item[]%
  }{\end{list}}}
\newlength{\marginoverhang}
\ifwidemargins\else\fi
\newlength{\fullwidth}
\usepackage{mathtools}
\mathtoolsset{showonlyrefs}

\usepackage[backend=biber,style=alphabetic,backref=true,giveninits=true,maxbibnames=99]{biblatex}
\DefineBibliographyStrings{english}{%
  backrefpage  = {Cited on page},%
  backrefpages = {Cited on pages},%
}
\usepackage{hyperref}

\definecolor{darkblue}{rgb}{0.2,0.4,0.9}
\hypersetup{colorlinks,breaklinks,
  linkcolor=darkblue,urlcolor=darkblue,
anchorcolor=darkblue,citecolor=darkblue}

\theoremstyle{plain}
\newtheorem{theorem}{Theorem}[section]
\newtheorem*{theorem*}{Theorem}
\newtheorem{lemma}[theorem]{Lemma}
\newtheorem{proposition}[theorem]{Proposition}
\newtheorem*{proposition*}{Proposition}
\newtheorem{corollary}[theorem]{Corollary}
\newtheorem*{corollary*}{Corollary}

\theoremstyle{definition}

\newtheorem{remark}[theorem]{Remark}
\AtBeginEnvironment{remark}{%
  \pushQED{\qed}%
}
\AtEndEnvironment{remark}{\popQED}

\newtheorem*{experiment*}{Experiment}

\DeclareMathOperator{\SL}{SL}
\DeclareMathOperator{\PSL}{PSL}

\newcommand{\todaysdate}{\the\year.\ifnum\month<10 0\fi\the\month.\ifnum\day<10 0\fi\the\day}

\newcommand{\OO}{\mathcal O}
\newcommand{\HH}{\mathbb H}
\newcommand{\QQ}{\mathbb Q}
\newcommand{\RR}{\mathbb R}
\newcommand{\ZZ}{\mathbb Z}
\newcommand{\kron}[2]{\left(\frac{#1}{#2}\right)}
\DeclareMathOperator{\Tr}{Tr}
\DeclareMathOperator{\sinc}{sinc}

\newcommand{\indic}{\mathbf{1}}
\newcommand{\witnesses}{\mathcal{D}(d)}
\newcommand{\exceptions}{\mathcal{E}^*}
\newcommand{\nosurface}{\mathcal{E}^{\circ}}
\newcommand{\candidate}{\numprint{5109486006063611631270529}}

\title[Closed totally geodesic surfaces in Bianchi orbifolds]{%
  Bianchi Orbifolds Containing Closed Embedded Totally Geodesic
  Surfaces, with New Pseudosquare Computations}
\author{David Lowry-Duda and Nina Zubrilina}
\date{}

\begin{document}
\raggedbottom

\begin{abstract}
  Jung and Reid proved that all but finitely many Bianchi orbifolds $\Omega_d = \HH^3 / \PSL_2(\OO_d)$ contain
  a closed embedded orientable totally geodesic surface, but without an explicit bound on the exceptions.
  We determine the complete classification of $d$ such that $\Omega_d$ contains a closed embedded orientable
  totally geodesic surface.

  Our approach comes in a few parts. We prove that every squarefree $d > 719$ admits such a surface by closely
  examining the arithmetic criterion of Jung and Reid.
  Their argument naturally leads to a too-large, but computable, bound closely related to Burgess-like bounds
  on inert primes.
  We improve the effective range by incorporating character sum estimates at ramified and $2$-adic primes.
  We close the final gap with two independent arguments relying on explicit computation for $d < 10^{18}$: one
  building on tables of negative pseudosquares, and an independent implementation of the doubly-enumerated
  sieve commonly used to compute pseudosquares efficiently.

  The arithmetic criterion fails for an explicit set of $45$ values of $d \leq 719$.
  We construct surfaces for $d = 10$, $21$, $26$, and $34$, and show that the remaining $41$ values have no
  closed embedded totally geodesic surface.

  The enumeration used in our computation is well-suited to searching for pseudosquares, and we applied it to
  all integers below $2 \times 10^{25}$.
  This confirms the pseudosquare $L_{373}$ and determines $L_{379}$, $L_{383}$, and $L_{389}$.
\end{abstract}

\maketitle

\section{Introduction}

Let $d > 0$ be squarefree, let $\OO_d$ denote the ring of integers of $\QQ(\sqrt{-d})$, let $\Gamma_d$ be the
Bianchi group $\PSL_2(\OO_d)$, and let $\Omega_d = \HH^3 / \Gamma_d$ be the associated Bianchi orbifold.
A \emph{totally geodesic surface} in $\Omega_d$ is the image of a geodesically immersed copy of $\HH^2$.
Jung and Reid~\cite{JR} showed that for all sufficiently large $d$ there are $\gg d$ closed embedded
orientable totally geodesic surfaces in $\Omega_d$, but did not make ``sufficiently large'' explicit.
In this article, we continue this classification.
Much of our approach is inspired by Jung and Reid, including notation and the convenience of using
\emph{surface} to mean {a quotient of $\HH^2$ by a discrete group of isometries}.

In their appendix, Jung and Reid list $89$ values of $d$ which they conjecture to contain the complete list of
$d$ for which $\Omega_d$ does not contain a closed embedded totally geodesic surface.
We show that they are correct, and the actual list of exceptions has $41$ values.

\begin{theorem}[Classification]\label{thm:main}
  Let $d>0$ be squarefree. The orbifold $\Omega_d$ contains a closed embedded totally geodesic surface if and
  only if $d$ does not belong to the following set of $41$ values.
  \begin{equation}
    \nosurface :=\left\{\begin{array}{@{}rrrrrrrrr@{}}
        1 &   2 &   3 &   5 &   6 &   7 &  11 &  14 &  15 \\
       17 &  19 &  23 &  31 &  35 &  39 &  41 &  47 &  51 \\
       55 &  59 &  71 &  79 &  87 &  95 & 111 & 119 & 131 \\
      143 & 159 & 167 & 191 & 215 & 231 & 239 & 287 & 311 \\
      359 & 479 & 551 & 671 & 719 &     &     &     &
    \end{array}\right\}.
  \end{equation}
  If $d\notin\nosurface$, there is such a surface that is orientable.
\end{theorem}

We start with a simple arithmetic criterion of Jung and Reid; for $d\geq5$, an integer $t$ with $0 < t < d/4$
that is a square modulo $d$ and is not of the form $\alpha^2 + d \beta^2$ with $\alpha,\beta\in\QQ$ produces a
closed embedded orientable surface, given by a Hermitian matrix $A$ with $-\det A=dt$.
We refer to such a $t$ as a \textbf{witness} for $d$, and we write $\mathcal D(d)$ for the set of witnesses
(cf.\ Section~\ref{sec:norm}).
For $d<5$ there are no witnesses.
By the Hasse--Minkowski theorem,  % chktex 8
$t$ is not of the form $\alpha^2+d\beta^2$ if and only if the Hilbert symbol ${(-d, t)}_v$ is $-1$ at some
place $v$ of $\QQ$.
Studying and searching for these $t$, we prove the following theorem.

\begin{theorem}[Arithmetic classification]\label{thm:arithmetic}
  A positive squarefree integer $d$ admits no witness if and only if
  $d$ belongs to the set
  $\exceptions:=\nosurface\cup\{10,21,26,34\}$ of $45$ values.
\end{theorem}

The proof in Jung and Reid that there are $\gg d$ surfaces in $\Omega_d$ relies on witness counting.
Our initial goal was to explicitly determine the bound when counting guaranteed witnesses.

But there is a difference between these two theorems.
A witness gives a surface, but each surface does not necessarily come from a witness.
The appendix to Jung and Reid contains $89$ candidate values for $d$ with no witness.
We believe two small mistakes led to this list being larger than necessary:
\begin{enumerate}
  \item
    Looking for witnesses $t$ that are coprime to the odd part of $d$ produces exactly their $89$ candidates
    for $d < 10^5$.
  \item 
    Jung and Reid's analysis applies to the most challenging case: when $d \equiv 3 \bmod 4$.
    But when $d \not \equiv 3 \bmod 4$, there is a small discrepancy coming from when the discriminants are
    $4d$ instead of $d$. This affects $\{ 10, 21, 26, 34 \}$.
\end{enumerate}
We discuss both in \S\ref{ssec:jr}.

\begin{corollary}\label{cor:four}
  For $d\in\{10,21,26,34\}$ the orbifold $\Omega_d$ contains a closed embedded orientable totally geodesic
  surface, although $d$ admits no witness.
\end{corollary}

% The surfaces of Corollary~\ref{cor:four} come from a generalisation of
% the criterion, Proposition~\ref{prop:content}, in which the role of $d$
% is played by any integer $K$ dividing all values of a Hermitian form.

For the $41$ values in $\nosurface$ there is no closed embedded totally geodesic surface, orientable or not.
For $d=1,2,3,7,11$ this follows from a theorem of Menasco~\cite{Menasco}.
In general we prove it in Section~\ref{sec:nonexistence} using a computational argument.
A closed embedded surface comes from a Hermitian form that cannot take small nonzero values.
A local--global principle for quaternary quadratic forms shows that it must take a value from an explicit
finite list, reducing attention to an explicit finite set (up to the action of $\SL_2(\OO_d)$).
We then describe and execute a computer search that shows that each candidate surface cuts through itself
(and give verifiable certificates).

\subsection{The Core Idea}

The proof of Theorem~\ref{thm:arithmetic} has three parts.
For $d\leq 10^7$ we search for witnesses directly.
For $d>10^7$ with $d\not\equiv7\bmod8$, and for $d\geq10^{17}$ with $d\equiv7\bmod8$, we prove the existence
of a witness analytically.
For $d \equiv 7 \bmod 8$ with $10^7 < d < 10^{18}$, we use direct computation (or use that others have tables
recording the results of similar computation, and in particular those of~\cite{Lukes}).

One way to find a witness is to use an \emph{inert} prime.
Let $p \nmid d$ be an odd prime with $\kron{-d}{p} = -1$, and suppose
that $t$ has odd $p$-adic valuation $\nu_p(t)$. Then
\begin{equation}
  {(-d, t)}_p = \kron{-d}{p}^{\nu_p(t)} = -1,
\end{equation}
and hence Hasse--Minkowski shows that $t \neq \alpha^2 + d \beta^2$.

To make this effective, for a fixed inert $p$, we look for a witness of the shape $t = pm$ with $p \nmid m$.
The witness conditions translate to $0 < pm < d/4$ and that $pm$ must be a square mod $d$.
We detect the second condition by
\begin{equation}\label{eq:ft_def}
  f(t) = \prod_{\ell \mid d_1}
  \left( 1 + \kron{t}{\ell} \right)
  =
  \sum_{e \mid d_1} \kron{t}{e},
\end{equation}
where the product is over primes and $d_1$ is the odd part of $d$.
Then $f(t) > 0$ exactly when $t$ is a square modulo $d$.
Summing $f(pm)$ over the admissible $m < d/(4p)$ gives one character sum for each divisor $e$ of $d_1$.
The divisor $e = 1$ contributes a main term of size $(1 - 1/p) \cdot d/(4p)$, while each $e > 1$ gives a sum
of a primitive character modulo $e$.

The P\'{o}lya--Vinogradov  % chktex 8
inequality bounds each of these by a constant times $\sqrt e\log e$.
In total, one can show the error is of size $\sqrt{d} K_d$ (up to a logarithmic factor in this sharp
formulation that can be removed with smoothing), where $K_d$ is the product of $1+\ell^{-1/2}$ over the odd
primes $\ell$ dividing $d$.
The main term dominates the error when $p \lesssim \sqrt{d}/K_d$ (again up to a logarithmic factor).

Thus a single sufficiently small inert prime produces a witness.
An odd prime $p\nmid d$ is inert in $\QQ(\sqrt{-d})$ exactly when $-d$ is a quadratic nonresidue modulo $p$,
hence this approach is informed by bounds for a least nonresidue.
Burgess-type bounds~\cite{Burgess} and their explicit versions~\cite{HLMMT} suggest one way to make this
effective, but explicit Burgess bounds for $d$ with many small prime factors lead to much worse bounds.

\medskip{}

More generally, we can fix any (possibly ramified) prime $q$ and look for witnesses of the shape $t = qu$ with
$q \nmid u$.
For odd $q$ (and writing $d = q d'$ when $q \mid d$), we see that
\begin{equation}\label{eq:localsymbol}
  {(-d, qu)}_q =
  \begin{cases}
    \kron{-d}{q}, & q \nmid d,\\[2pt]
    \kron{d'}{q} \kron{u}{q}, & q \mid d.
  \end{cases}
\end{equation}
The behavior at $q = 2$ gives a character of ${(\ZZ/8\ZZ)}^\times$ times a sign.
The behavior of this function of $u$ is governed by the splitting of $q$ in $\QQ(\sqrt{-d})$.
\begin{itemize}
  \item When $q$ \emph{splits}, the symbol is constantly $+1$, and there is no obstruction at $q$.
  \item When $q$ is \emph{inert}, the symbol is constantly $-1$.
  \item When $q$ is \emph{ramified}, the symbol is, up to a sign depending on $d$ and $q$, a nontrivial
    quadratic character of $u$.
    Half of the residue classes give $-1$ and can yield witnesses.
\end{itemize}

The strategy is similar to the inert case above: count $u$ with $0<u<d/(4q)$ for which $qu$ is a square modulo
$d$, \emph{and} where $u$ is in a residue class where the overall symbol is $-1$.
Ultimately a single inert \emph{or ramified} odd prime that is sufficiently small will guarantee a witness,
and all the work goes into determining what ``sufficiently small'' means.

Using ramified primes offers additional computational advantages.
For a given $d$, it is trivial to determine the small ramified primes dividing $d$ (unlike the computationally
annoying task of finding small inert primes).
In addition, if there are no small ramified primes or inert primes below some threshold, then
$\kron{-d}{p} = 1$ for all those primes.
Thus $-d$ behaves like a pseudosquare and allows us to apply the literature on pseudosquare tabulation.

\medskip{}

The main theorems are assembled from the following three results, in which
\begin{equation}\label{eq:Kd_Td_def}
  K_d = \prod_{\substack{\ell \mid d \\ \ell \; \textup{odd prime}}}
  \left( 1 + \ell^{-1/2} \right),
  \qquad
  T(d) = \frac{\sqrt{d}}{25 K_d}.
\end{equation}

\begin{theorem}[Inert Prime]\label{thm:single}
  Let $d\geq 5$ be squarefree.
  If there is an odd prime $p$ with $\kron{-d}{p} = -1$ and $p \leq T(d)$, then there is a witness
  $t$ with ${(-d, t)}_p = -1$.
  %$t=pm$ with $p\nmid m$.
\end{theorem}

\begin{theorem}[The Prime $2$ and Ramified Primes]\label{thm:count}
  Let $d\geq 5$ be squarefree. If either
  \begin{enumerate}
    \item $d\not\equiv7\bmod 8$ and $\sqrt{d}>128 K_d$, or
    \item some odd prime $p\mid d$ satisfies $p\leq T(d)$,
  \end{enumerate}
  then there is a witness.
  In the first case there is a witness $t$ with ${(-d, t)}_2 = -1$.
  In the second case there is a witness $t$ with ${(-d, t)}_p = -1$.
\end{theorem}

\begin{theorem}[Direct Verification]\label{thm:direct}
  For $1\leq d\leq 10^7$ squarefree, the values of $d$ with no witness are precisely those in $\exceptions$.
\end{theorem}

Theorem~\ref{thm:single} is proved in Section~\ref{sec:inert} and Theorem~\ref{thm:count} in Section~\ref{sec:ramified}.
We put the ranges together and give the direct verification in Section~\ref{sec:bookkeeping}.

\subsection{Counting Surfaces}

The function $f(t)$ in~\eqref{eq:ft_def} counts the square roots of $t$ modulo $d$ and each pair $\pm m_0$
of square roots of a witness gives its own surface.
Lemma~\ref{lem:roots} shows that the number of distinct surfaces obtained in this way from the witnesses in an
interval $I$ is exactly
\[
  \frac12 \sum_{t\in I\cap\mathcal D(d)} f(t).
\]
This allows us to render the general lower bound of Jung and Reid explicit.

\begin{theorem}[Witness counting in intervals]\label{thm:intervals}
  Let $d$ be squarefree and $I\subseteq(0,d/4)$ an interval of length $H$.
  If $d\geq10^{100}$ and $H\geq d^{0.99}$, then
  \begin{equation}\label{eq:explicitcount}
    \sum_{t\in I\cap\mathcal D(d)} f(t)\geq \frac{H}{10000}.
  \end{equation}
\end{theorem}

\begin{corollary}\label{cor:linear}
  For squarefree $d\geq10^{100}$, there are at least $d/80000$ closed embedded orientable totally geodesic
  surfaces in $\Omega_d$.
\end{corollary}
\begin{proof}
  Take $I=(0,d/4)$ in~\eqref{eq:explicitcount} and recognize the count of distinct
  surfaces from Lemma~\ref{lem:roots}.
\end{proof}

This corollary is explicit and reduces the problem of classifying when $d$ has a witness to a finite set, but
$10^{100}$ is far too large to be resolved by direct computation.
As Theorem~\ref{thm:arithmetic} covers the actual witness-based classification, we did not try to optimize the
bounds here.
Theorem~\ref{thm:intervals} is proved in Section~\ref{sec:intervals}.

\subsection{Computations and Pseudosquares}

In an earlier version of this paper, we focused on inert primes and reduced the finite search space to
approximately $d < 10^{52}$.
This is far beyond the reach of a direct search.
To narrow the gap we implemented a doubly focused enumeration, based on the method of
Bernstein~\cite{Bernstein}, which lists the integers in a long interval that satisfy prescribed quadratic
residue conditions at all small primes.
We were able to execute this computation for $d < 10^{22}$, but were far from able to fully resolve the gap
using only that technique.

Including ramified primes, the pure analytic argument reduces the finite search space to $10^{17}$.
This is comfortably within our earlier computation, but also sufficiently small to allow tables of
pseudosquares to be sufficient.
We describe both the (reduced) computation for $d < 10^{18}$ and the pseudosquare-table approach (cf.\
Proposition~\ref{prop:computation}).
Both are computationally straightforward and run on a laptop overnight (about $70$ core-hours on an Apple M4).

Doubly focused enumeration was designed for the search for \emph{pseudosquares}.
For an odd prime $p$, the pseudosquare $L_p$ is the least positive integer $n\equiv1\bmod8$ that is not a
perfect square and is a quadratic residue modulo every odd prime $q\leq p$.
Having run a larger, more complicated doubly focused enumeration to find witnesses, we also chose to run a
simpler doubly focused enumeration with pure pseudosquare conditions.

We enumerate every integer below $2\times10^{25}$ that satisfies the conditions defining $L_{373}$
in Theorem~\ref{thm:pseudosquares}.
This computation confirms the largest pseudosquare in the literature, $L_{373}$, due to
Sorenson~\cite{Sorenson}, and determines the next three:
\begin{align*}
  L_{379}=L_{383}&=\candidate \approx5.11\times10^{24},\\
  L_{389}&=\numprint{12299505549823064272744801}
  \approx1.23\times10^{25}.
\end{align*}
As our search went through $2 \times 10^{25}$, we have shown that $L_{397} > 2 \times 10^{25}$.
and $L_{397}>2\times10^{25}$.
This computation relied on $\numprint{473000}$ core-hours on cloud compute.
This program, as well as programs supporting all other computations in this paper, is linked and described in
Appendix~\ref{sec:code}.

\subsection{Notation}

Throughout, $d$ is a positive squarefree integer and $d_1$ is its odd part.
The letters $p$, $\ell$ and $\varpi$ denote primes.
We usually let $q$ denote a prime, but it also denotes the modulus of a
character when discussing character sums.
We write $\nu_p$ for the $p$-adic valuation.
The symbol $\kron{\cdot}{\cdot}$ is the Legendre symbol, the Jacobi symbol or
the Kronecker symbol, according to its lower argument.
An integer $t$ is a \emph{square modulo $d$} if $t\equiv m^2\bmod d$ for some
integer $m$ with no condition on coprimality.
We write $[[ A ]]$ for a quantity of absolute value at most $A$.

\section{The Norm Criterion}\label{sec:norm}

We revisit Jung and Reid~\cite{JR} to give a simple arithmetic condition that is sufficient for the existence
of a closed embedded orientable totally geodesic surface in $\Omega_d$.
Much of this section closely follows their work, except that we also pay attention to witnesses without
coprimality conditions.

This leads us to evaluate the Hilbert symbols that decide whether an integer $t$ is
a norm from $\QQ(\sqrt{-d})$, that is, whether
$t \in \{ \alpha^2 + d \beta^2 \colon (\alpha, \beta) \in \QQ^2 \}$.
Recall that in this paper, $d$ is a positive squarefree integer and \emph{surface} is used in the sense
of~\cite{JR} (a quotient of $\HH^2$ by a discrete group of isometries).
We say that such a surface is \emph{embedded} if every translate of $P$ by an element of $\PSL_2(\OO_d)$
either equals $P$ or is disjoint from $P$.

\subsection{Arithmetic Witnesses}

Closely following Jung and Reid~\cite{JR}, a circle $a\lvert z\rvert^2+\overline Bz+B\overline z+c=0$ with
$a,c\in\ZZ$, $B\in\OO_d$ and $D=\lvert B\rvert^2-ac>0$ bounds a hyperbolic plane in $\HH^3$ whose image in
$\Omega_d$ is an immersed totally geodesic surface.
We record the circle by the Hermitian matrix
$A=\left(\begin{smallmatrix}a&B\\ \overline B&c\end{smallmatrix}\right)$,
so that the circle is $\zeta^*A\zeta=0$ for $\zeta=(z,1)^{\mathsf T}$.
Here $M^*$ is the conjugate transpose of $M$, and $\gamma\in\SL_2(\OO_d)$ acts by $A\mapsto\gamma^*A\gamma$.
The matrix chosen to represent a circle is determined up to a nonzero real scalar.
We call $D$ the discriminant of the form and note that $D = -\det A$.
The determinant depends on the scaling used to represent the circle; we use a normalization that also appears
in the work of Jung and Reid.

\begin{proposition}[{\cite[Proposition 5.4]{JR}}]\label{prop:jr54}
  Let $d \geq 5$ be squarefree.
  Let $m_0, c \in \mathbb{Z}$ satisfy $0 < m_0 < d/2$ and $0 < t := m_0^2 - dc < d/4$.
  Then the Hermitian matrix
  $A = \begin{pmatrix} d & m_0 \sqrt{-d} \\ -m_0 \sqrt{-d} & dc \end{pmatrix}$
  corresponds to an orientable embedded totally geodesic surface in $\Omega_d$ with $D=dt$.
\end{proposition}

\begin{proof}
  We give a short proof as a similar computation will later count surfaces.
  Put $\delta=\sqrt{-d}$ and
  $J=\left(\begin{smallmatrix}0&1\\-1&0\end{smallmatrix}\right)$.
  We have $D=m_0^2d-d\cdot dc=dt$.
  Complex conjugation acts trivially on $\OO_d/(\delta)$ since $\OO_d=\ZZ[\theta]$ with
  $\theta-\overline\theta\in\{\delta,2\delta\}$.
  Also $d/\delta=-\delta$, so that $A/\delta\equiv m_0J\bmod(\delta)$.
  For $\gamma\in\SL_2(\OO_d)$ write $A'=\gamma^*A\gamma$.
  Then $\gamma^*\equiv\gamma^{\mathsf T}\bmod(\delta)$ and
  $\gamma^{\mathsf T}J\gamma=(\det\gamma)J=J$, so that
  \begin{equation}\label{eq:alternating}
    A'/\delta\equiv m_0\gamma^{\mathsf T}J\gamma
    =m_0J\equiv A/\delta\pmod{(\delta)}.
  \end{equation}
  Thus $A'-A$ has entries in $\delta^2\OO_d=d\OO_d$, and its determinant lies in $d^2\OO_d$.
  As $A' - A$ is Hermitian, this determinant is real, and hence lies in $d^2\ZZ$.

  On the other hand, for $2\times2$ matrices with $\det A'=\det A=-D$,
  \[
    \det(A'-A)=D\bigl(\Tr(A'A^{-1})-2\bigr).
  \]
  In particular the trace is real.
  If it were in $[-2,2)$, the right side would be a nonzero multiple of $d^2$ of absolute value at most
  $4D<d^2$, which is impossible.
  Hence either the trace is $2$ or has absolute value strictly larger than $2$.

  By~\cite[Lemma 3.2]{JR}, two distinct planes whose matrices $A$, $A'$ have the same discriminant intersect
  exactly when $\lvert\Tr(A'A^{-1})\rvert<2$.
  Thus every translate of our plane is either disjoint or equal to the plane, hence the surface is embedded
  (cf.~\cite[Corollary 3.3]{JR}).

  Finally, let $\gamma$ stabilize the plane.
  Then $A'$ is a real multiple of $A$ with the same determinant, i.e.\ $A'=\pm A$.
  Further, the sign is $-$ exactly when $\gamma$ exchanges the two sides of the plane since the sides are
  where the form $\zeta^*A\zeta$ is positive and where it is negative.
  But $A'=-A$ has trace $-2$, which we determined was impossible above.
  Thus no element of the stabilizer exchanges the sides and the surface is orientable.
  % As an orientation-preserving isometry of $\HH^3$ that preserves a plane reverses the orientation of the
  % plane exactly when it exchanges its sides, the surface is orientable as well.
\end{proof}

\begin{lemma}[{\cite[Lemma 3.1(2), Corollary 5.5]{JR}}]\label{lemma:jr55}
  With the same notation as in Proposition~\ref{prop:jr54}, if $t \neq \alpha^2 + d \beta^2$ for all $\alpha,
  \beta \in \QQ$, then the surface is closed.
\end{lemma}
\begin{proof}
  By~\cite[Lemma 3.1(2)]{JR}, if the surface is not closed, then $D$ is a norm from $\QQ(\sqrt{-d})$ and takes
  the form $\alpha^2+d\beta^2$ with $\alpha,\beta\in\QQ$.
  Since $D=dt$ and $d$ is the norm of $\sqrt{-d}$, the integer $D$ is a norm if and only if $t$ is.
\end{proof}

For $d\geq5$ squarefree we define the \textbf{witness set}
\begin{equation}
  \label{eq:witnesses}
  \mathcal{D}(d) = \{
    t \in \mathbb{Z} : 0 < t < d/4,\
    t \equiv \square \bmod d,\
    t \notin N_{\QQ(\sqrt{-d})/\QQ}(\QQ(\sqrt{-d})^\times)
  \},
\end{equation}
and we call its elements \emph{witnesses} for $d$.
Here $t\equiv\square\bmod d$ means that $t\equiv m^2\bmod d$ for some integer $m$.
Note that we do not require $t$ to be coprime to $d$.
For $d<5$ there is no integer $t$ with $0<t<d/4$, and we put $\mathcal D(d)=\varnothing$.

Let $d_1$ denote the odd part of $d$.
For $t\in\ZZ$ put
\begin{equation}\label{eq:ft}
  f(t) = \prod_{\ell \mid d_1} \left( 1 + \kron{t}{\ell} \right)
  = \sum_{e \mid d_1} \kron{t}{e}
  = \#\{m\bmod d: m^2\equiv t\bmod d\}
\end{equation}
where the product is over primes.
The second equality uses that $d$ is squarefree.
For the third equality, note that the $\ell$th factor is the number of square roots of $t$ modulo $\ell$ (and
$t$ has exactly one square root modulo $2$); hence the Chinese remainder theorem shows that this is the number
of square roots modulo $d$.
In particular $f(t)\geq 0$, and $f(t)>0$ exactly when $t\equiv\square\bmod d$.

\begin{lemma}\label{lem:roots}
  Let $d\geq5$ be squarefree and $t\in\witnesses$.
  Then $f(t)$ is even and positive, and there are exactly $f(t)/2$ integers $m_0\in(0,d/2)$ with
  $m_0^2\equiv t\bmod d$.
  Applying Proposition~\ref{prop:jr54} to these $m_0$ with $c=(m_0^2-t)/d$ gives $f(t)/2$ closed embedded
  orientable totally geodesic surfaces in $\Omega_d$ with pairwise distinct images.
  Different witnesses give disjoint sets of surfaces.
\end{lemma}

\begin{proof}
  By~\eqref{eq:ft} there are $f(t)>0$ roots $m$ of $m^2\equiv t\bmod d$ with $0\leq m<d$.
  The root $m=0$ does not occur, as $0<t<d$.
  If $d$ is even, the root $m=d/2$ does not occur either: writing $d=2d''$ we would have $t\equiv d''^2\equiv
  d''\bmod 2d''$, while $0<t<d/4$.
  Hence $m\mapsto d-m$ is an involution without fixed points on the set of roots, and exactly half of them,
  $f(t)/2$ in number, lie in $(0,d/2)$.
  For each such $m_0$, Proposition~\ref{prop:jr54} and Lemma~\ref{lemma:jr55} give a closed embedded
  orientable totally geodesic surface.

  Now suppose that two of the planes so obtained, from $(t_1,m_1)$ and $(t_2,m_2)$, have the same image in
  $\Omega_d$.
  Then some translate of the first plane equals the second.
  But the second plane is covered by its intersections with the countably many translates of the first and an
  intersection of two distinct planes is empty or a geodesic, and thus countably many of them cannot cover a
  plane.
  This shows that the matrices must satisfy $A_2=s\gamma^*A_1\gamma$ for some $\gamma\in\SL_2(\OO_d)$ and
  $s\in\RR^\times$.

  Again put $\delta=\sqrt{-d}$.
  For each of the two matrices, the ideal of $\ZZ$ generated by the values
  $\zeta^*A_i \zeta$ for $\zeta\in\OO_d^2$ is $d\ZZ$.
  (For general $\zeta=(x,y)$, the value is
  $d\lvert x\rvert^2+dc_i\lvert y\rvert^2 +m_i\Tr_{\QQ(\delta)/\QQ}(\delta\overline xy)$.
  Observe that $\Tr_{\QQ(\delta)/\QQ}(\delta\OO_d)\subseteq d\ZZ$, and the choice $\zeta = (1,0)$ gives
  exactly $d$).
  As $\zeta \mapsto \gamma \zeta$ is a bijection of $\OO_d^2$, the values generated by $A_1$ and
  $\gamma^* A_1 \gamma$ under conjugation by $\zeta$ agree.
  Recalling that $A_2 = s \gamma^* A_1 \gamma$ and that the ideals generated by $A_1$ and $A_2$ under
  conjugation is $d\ZZ$, it follows that $s = \pm 1$.
  Taking determinants then shows that $t_1 = t_2$.

  Now~\eqref{eq:alternating} gives $m_2\equiv\pm m_1\bmod(\delta)$.
  An integer $n$ divisible by $\delta$ in $\OO_d$ satisfies $d\mid n^2$ on taking norms, and hence
  $d\mid n$ as $d$ is squarefree.
  Finally, we conclude that $m_2\equiv\pm m_1\bmod d$, and thus $m_1=m_2$ as both are in the interval
  $(0,d/2)$.
\end{proof}

In particular every witness gives a surface.
The proof of Proposition~\ref{prop:jr54} uses only that all values of the Hermitian
form are divisible by $d$ and that $4D<d^2$.
A similar argument using any integer in place of $d$ can be made, potentially giving surfaces that do not
come from witnesses (cf.~\S\ref{ssec:surfaces_no_witnesses}).

\begin{proposition}[Generalized witnesses]\label{prop:content}
  Let $K\geq1$ be an integer and let
  $A=\left(\begin{smallmatrix}a&B\\ \overline B&c\end{smallmatrix}\right)$
  with $a,c\in K\ZZ$ and $B\in\OO_d$ such that $\Tr_{\QQ(\sqrt{-d})/\QQ}(Bz)\in K\ZZ$ for every $z\in\OO_d$.
  Put $D=\lvert B\rvert^2-ac$ and suppose that $0<4D<K^2$.
  Then $A$ corresponds to an embedded orientable totally geodesic surface in $\Omega_d$.
  This surface is closed if $D$ is not of the form $\alpha^2+d\beta^2$ with $\alpha,\beta\in\QQ$.
\end{proposition}

\begin{proof}
  Let
  $\gamma=\left(\begin{smallmatrix}p&q\\r&s\end{smallmatrix}\right)
  \in\SL_2(\OO_d)$ and
  $A'=\gamma^*A\gamma=\left(\begin{smallmatrix}a'&B'\\
  \overline{B'}&c'\end{smallmatrix}\right)$.
  For $\zeta=(x,y)\in\OO_d^2$ we have
  $\zeta^*A\zeta=a\lvert x\rvert^2+c\lvert y\rvert^2+\Tr(B\overline xy)
  \in K\ZZ$.
  As $a'$ and $c'$ are the values of this form at the columns of $\gamma$, they lie in $K\ZZ$. Next,
  \[
    B'=\overline p(aq+Bs)+\overline r(\overline Bq+cs)
      \equiv\overline psB+\overline rq\overline B\pmod{K\OO_d}.
  \]
  Let $\mathfrak d=(\theta-\overline\theta)$ be the different of $\OO_d=\ZZ[\theta]$.
  The hypothesis on $B$ says that $\beta=B/K$ lies in $\mathfrak d^{-1}$.
  Thus $\beta+\overline\beta\in\ZZ$, so that $\overline B\equiv-B\bmod K\OO_d$, and, using $ps-qr=1$,
  \[
    B'-B\equiv(\overline ps-\overline rq-1)B
      =\bigl((\overline p-p)s-(\overline r-r)q\bigr)K\beta
      \pmod{K\OO_d}.
  \]
  As $\overline x-x\in\mathfrak d$ for every $x\in\OO_d$, the right side
  lies in $K\mathfrak d\mathfrak d^{-1}=K\OO_d$.
  Hence $B'-B\in K\OO_d$, and
  \[
    \det(A'-A)=(a'-a)(c'-c)-\lvert B'-B\rvert^2\in K^2\ZZ.
  \]
  As in the proof of Proposition~\ref{prop:jr54}, this determinant equals $D(\Tr(A'A^{-1})-2)$, and a trace in
  $[-2,2)$ would make it a nonzero multiple of $K^2$ of absolute value at most $4D<K^2$.
  The rest of that proof applies without any modification.
  The last assertion is as in Lemma~\ref{lemma:jr55} (which comes from~\cite[Lemma 3.1(2)]{JR}).
\end{proof}

The hypotheses on $a$, $c$ and $B$ say exactly that $K$ divides every value of $Q_A(\zeta)=\zeta^*A\zeta$ on
$\OO_d^2$.
Proposition~\ref{prop:jr54} is the case $K=d$ and $B=m_0\sqrt{-d}$.
With this setup done, we proceed with almost no further input from geometry.

\subsection{Representability Lemmas}

For a place $v$ of $\QQ$ and $a,b\in\QQ^\times$, let $(a,b)_v$ denote the Hilbert symbol: it is $1$ if
$z^2=ax^2+by^2$ has a nonzero solution in $\QQ_v$ and $-1$ otherwise.

\begin{lemma}\label{lem:hasse}
  Let $t$ be a positive integer and recall that $d$ is squarefree.
  Then $t = \alpha^2 + d \beta^2$ for some $\alpha, \beta \in \QQ$ if and only if $(-d, t)_v = 1$ for every
  place $v$ of $\QQ$.
  Thus a single prime $q$ with Hilbert symbol $(-d, t)_q = -1$ demonstrates that $t \neq \alpha^2 +
  d \beta^2$.
\end{lemma}

\begin{proof}
  The equation $t = \alpha^2 + d \beta^2$ is solvable over $\QQ$ if and only if $z^2 = -dx^2 + ty^2$ has a
  nonzero rational solution. (A solution to the latter with $y = 0$ would imply that $-d$ is a rational
  square, which is false).
  By the Hasse--Minkowski theorem the ternary form $z^2+dx^2-ty^2$ has a nonzero rational zero if and only if
  it has one in every $\QQ_v$, which is the condition $(-d,t)_v=1$ for every $v$.
  See~\cite[Chapters III and IV]{Serre} for additional background.
\end{proof}

At the real place $(-d,t)_\infty=1$, as $t>0$.
At finite primes we use the explicit formulas of~\cite[Chapter III, \S1, Theorem 1]{Serre}.
For nonzero integers $a, b$, we separate the odd parts:
\[
  a = 2^i a', \qquad b = 2^j b', \qquad 2 \nmid a'b'.
\]
Then
\begin{equation}\label{eq:twohilbert}
  (a, b)_2 = (-1)^{\varepsilon(a') \varepsilon(b') + i \omega_2(b') + j \omega_2(a')}
\end{equation}
where
\begin{equation}
  \varepsilon(x) = \frac{x - 1}{2}\bmod 2, \qquad \omega_2(x) = \frac{x^2 - 1}{8} \bmod 2.
\end{equation}
We see that $\varepsilon(x) = 1$ exactly when $x \equiv 3 \bmod 4$, and $\omega_2(x) = 1$ exactly when
$x \equiv \pm 3 \bmod 8$.
For any odd prime $p$, writing $a = p^i a'$ and $b = p^j b'$ with $p \nmid a' b'$, we have
\begin{equation}
  \label{eq:oddhilbert} (a, b)_p = (-1)^{i j \varepsilon(p)} \kron{a'}{p}^j \kron{b'}{p}^i.
\end{equation}
In particular $(-d,t)_p=1$ for every odd prime $p\nmid dt$.

Inert primes give direct and immediate obstructions, but we need to compute a few more for later use.

\begin{lemma}[Inert]\label{lemma:inert}
  Let $p$ be an odd prime with $p \nmid d$ and $\kron{-d}{p} = -1$.
  Let $t \geq 1$ have $\nu_p(t)$ odd.
  Then $(-d, t)_p = -1$ and thus $t \neq \alpha^2 + d \beta^2$.
\end{lemma}

\begin{proof}
  Take $a=-d$ and $b=t$ in~\eqref{eq:oddhilbert}, so that $i=0$ and
  $j=\nu_p(t)$. We obtain $(-d,t)_p=\kron{-d}{p}^{\nu_p(t)}=-1$.
\end{proof}

\begin{lemma}[Odd Ramified]\label{lemma:odd_ramified}
  Let $p \mid d$ be an odd prime, $d = p d'$, and let $t = p^ju$ with $j\geq0$ and $p \nmid u$.
  Then
  \begin{equation}\label{eq:ramifiedall}
    (-d,t)_p=\kron{d'}{p}^{j}\kron{u}{p}.
  \end{equation}
  In particular, if $t=pu$ with $p\nmid u$, then $(-d, t)_p = \kron{d' u}{p}$, and a value of $u$ for which
  $\kron{d' u}{p} = -1$ demonstrates that $t \neq \alpha^2 + d \beta^2$.
\end{lemma}

\begin{proof}
  Formula~\eqref{eq:oddhilbert} with $a=-d=p\cdot(-d')$ and $b=t$, so
  that $i=1$, gives
  \[
    (-d,t)_p
    =\kron{-1}{p}^{j}\kron{-d'}{p}^{j}\kron{u}{p}
    =\kron{d'}{p}^{j}\kron{u}{p}.\qedhere
  \]
\end{proof}

\begin{lemma}[$2$-adic, odd $d$]\label{lemma:2adic_oddd}
  Let $d$ be odd and $t = 2u$ with $u$ odd.
  Then $(-d, 2u)_2 = (-1)^{\varepsilon(-d)\varepsilon(u) + \omega_2(-d)}$.
  Thus $(-d, 2u)_2 = -1$ exactly in the following cases:
  \begin{align}
    d \equiv 3 \bmod 8 &\colon \textup{every odd } u \quad (2 \; \textup{inert}), \\
    d \equiv 5 \bmod 8 &\colon u \equiv 1 \bmod 4 \quad (2 \; \textup{ramified}), \\
    d \equiv 1 \bmod 8 &\colon u \equiv 3 \bmod 4 \quad (2 \; \textup{ramified}).
  \end{align}
  Thus $t \neq \alpha^2 + d \beta^2$ in these cases.
  If $d\equiv7\bmod8$, then $(-d,2u)_2=1$ for every odd $u$.
\end{lemma}

\begin{proof}
  The formula is~\eqref{eq:twohilbert} with $a=-d$ and $b=2u$.
  We use exactly the following four pairs:
  \[
    \begin{array}{c|cccc}
      x\bmod8&1&3&5&7\\ \hline
      (\varepsilon(x),\omega_2(x))&(0,0)&(1,1)&(0,1)&(1,0)
    \end{array}
  \]
  For $d\equiv1,3,5,7\bmod8$ we have $-d\equiv7,5,3,1\bmod8$, and the exponents are $\varepsilon(u)$, $1$,
  $1+\varepsilon(u)$ and $0$, respectively.
\end{proof}

\begin{lemma}[$2$-adic, even $d$]\label{lemma:2adic_evend}
  Let $d = 2d''$ with $d''$ odd. Let $t = 2u$ with $u$ odd.
  Then $(-d, 2u)_2 = (-1)^{\varepsilon(-d'') \varepsilon(u) + \omega_2(u) + \omega_2(-d'')}$, which is $-1$
  exactly when
  \begin{align}
    d \equiv 2 \bmod 16 &\colon u \equiv 5, 7 \bmod 8, \\
    d \equiv 6 \bmod 16 &\colon u \equiv 1, 7 \bmod 8, \\
    d \equiv 10 \bmod 16 &\colon u \equiv 1, 3 \bmod 8, \\
    d \equiv 14 \bmod 16 &\colon u \equiv 3, 5 \bmod 8.
  \end{align}
  Thus $t \neq \alpha^2 + d \beta^2$ in these cases.
\end{lemma}

\begin{proof}
  The formula is~\eqref{eq:twohilbert} with $a=-d=2\cdot(-d'')$ and $b=2u$.
  In the four cases $-d''\equiv7,5,3,1\bmod8$.
  Writing $e=\varepsilon(u)$ and $w=\omega_2(u)$, the exponents in the order displayed are therefore $e+w$,
  $1+w$, $1+e+w$ and $w$.
  Reading off from the table in the previous proof where each is odd gives exactly the indicated classes.
\end{proof}

\begin{remark}\label{rem:seven}
  The last two lemmas cover every squarefree $d \not\equiv 7 \bmod 8$,
  provided we can find an appropriate odd $u<d/8$ with $2u$ a square
  modulo $d$.
  For $d \equiv 7 \bmod 8$ the prime $2$ splits in $\QQ(\sqrt{-d})$ and
  gives no obstruction.
  This will be the ``hard case''.
\end{remark}

\begin{remark}\label{rem:certificate}
  For a given $d$, we refer to a tuple $(p, t, m_0)$ as a witness certificate.
  By checking that $0<t<d/4$, $0<m_0<d/2$ and $m_0^2\equiv t\bmod d$, and by evaluating the Hilbert symbol
  $(-d,t)_p$, one can verify that $t$ is a witness.
  Table~\ref{tab:jr} is a list of such certificates.
\end{remark}

\section{Smoothed Character Sums and the Inert Case}\label{sec:inert}

To productively use the inert prime lemma, Lemma~\ref{lemma:inert}, we need an inert prime $p$ and an integer
$t$ with $0<t<d/4$ and $\nu_p(t)=1$ that is a square modulo $d$.
We count such $t$ with the function $f$ of~\eqref{eq:ft}.
Expanding $f(t)=\sum_{e\mid d_1}\kron{t}{e}$, the divisor $e=1$ gives a main term
and each $e>1$ gives a sum of the Jacobi symbol modulo $e$, which is a
primitive character since $e$ is odd and squarefree.
With a sharp cutoff
and the P\'{o}lya--Vinogradov inequality % chktex 8
each sum of $\kron{\cdot}{e}$ over an interval is $O(\sqrt e\log e)$, which would lead to a threshold of the
shape $p\ll\sqrt d/(K_d\log d)$.
We can make this explicit (and remove the logarithm) with smoothing.

\begin{lemma}[Bounded Variation]\label{lem:var}
  If $g: \RR \longrightarrow \RR$ is of bounded variation and of compact support,
  then
  \begin{equation}
    \left \lvert \sum_{n \in \ZZ} g(n) - \int_\RR g \right \rvert
    \leq \frac{1}{2} \mathrm{Var}(g).
  \end{equation}
\end{lemma}

% Hello Real Analysis I again.
\begin{proof}
  The difference is $\sum_n\int_{n-1/2}^{n+1/2}(g(n)-g(x))\,dx$.
  We compute that
  \begin{equation*}
    \sum_n \Bigl(
      \int_{n - 1/2}^n 
      +
      \int_{n}^{n + 1/2}
    \Bigr)
    \lvert g(x) - g(n) \rvert dx
    \leq
    \sum_n \frac{1}{2} \bigl( \mathrm{Var}_{n-1/2}^n + \mathrm{Var}_n^{n + 1/2} \bigr)(g)
    \leq \frac{1}{2} \mathrm{Var}(g).
    \qedhere
  \end{equation*}
\end{proof}

For reals $u < v$, the \emph{triangle weight} on $(u, v)$ is the continuous function
$w:\RR \longrightarrow [0, 1]$ that vanishes outside $(u, v)$, equals $1$ at the midpoint $(u+v)/2$, and is
linear on each half of $[u, v]$.
Explicitly, with $c = (u+v)/2$ and $R = (v-u)/2$,
\[
  w(x) = \max(0, 1 - \lvert x - c \rvert / R).
\]

\begin{lemma}[Smoothed P\'{o}lya--Vinogradov] % chktex 8
  \label{lem:smooth}
  Let $\chi$ be a primitive Dirichlet character modulo $q\geq3$, and let $w$ be the triangle weight on an
  interval $(u,v)$. Then
  \begin{equation}
    \left|\sum_{n\in\ZZ}\chi(n)w(n)\right|\leq\sqrt{q},
  \end{equation}
  independently of the length or location of the interval.
\end{lemma}

\begin{proof}
  Put $R=(v-u)/2$.
  Up to translation, $w$ is $1/R$ times the convolution of the indicator of $[0,R]$ with itself.
  Write $\widehat w(\xi)=\int_\RR w(x)e^{-2\pi i x\xi}\,dx$ and put
  $\Phi_R(\xi)=\int_0^R e^{-2\pi i x\xi}\,dx$, so that $\lvert\widehat w(\xi)\rvert=|\Phi_R(\xi)|^2/R$.
  Direct computation shows this is $O(\xi^{-2})$, and $w$ is continuous.
  Thus Poisson summation applies in each residue class modulo $q$, giving
  \[
    \sum_{n\in\ZZ}\chi(n)w(n)
    =\frac1q\sum_{k\in\ZZ}\widehat w(k/q)\sum_{a\bmod q}\chi(a)e^{2\pi iak/q}.
  \]
  As $\chi$ is primitive, the inner sum is $\overline\chi(k)$ times the Gauss sum of $\chi$ and thus has size
  bounded in absolute value by $\sqrt q$.
  In particular the term $k=0$ vanishes, and
  \[
    \left|\sum_{n\in\ZZ}\chi(n)w(n)\right|
    \leq
    \frac{1}{R\sqrt q}\sum_{k\ne0}|\Phi_R(k/q)|^2.
  \]

  Write $R=mq+r$ with $m\geq0$ an integer and $0\leq r<q$.
  Then $\Phi_R(k/q)=\Phi_r(k/q)$ for $k\ne0$, as $x\mapsto e^{-2\pi ixk/q}$ integrates to zero over each full
  period.
  The indicator of $[0,r]$, as a function on $\RR/q\ZZ$, has Fourier coefficients $\Phi_r(k/q)/q$, and
  Parseval's identity gives
  \[
    \sum_{k\ne0}|\Phi_R(k/q)|^2=qr-r^2\leq qR.
  \]
  The lemma follows.
\end{proof}

As the bound does not depend on the interval, we may dilate and translate triangles freely.

For the remainder of this section, unless stated otherwise, let $d \geq 5$ denote a squarefree integer,
let $I\subseteq(0,d/4)$ be an open interval of length $H=2L$ and midpoint $b$, and let
\[
  w(x)=\max(0,1-|x-b|/L),\qquad B_d=\sqrt d K_d,
\]
with $K_d$ as in~\eqref{eq:Kd_Td_def}.
Then $w$ is the triangle weight on $I$, positive exactly on $I$. The integral of $w$ is $L$ and its total
variation is $2$.

\begin{lemma}[Counting in arithmetic progressions]\label{lem:progression}
  For an integer $a\geq1$, let $F_a=\sum_{a\mid t} w(t)f(t)$.
  Then
  \begin{equation}\label{eq:Fa}
    F_a=L/a + [[ B_d ]],
  \end{equation}
  where $[[ X ]]$ denotes a quantity bounded in absolute value by $X$.
  If $(a,d_1)=1$, the same estimate holds for the sum
  $F_{a,r}=\sum_{t\equiv r\bmod a}w(t)f(t)$ for any integer $r$.
\end{lemma}

\begin{proof}
  Write $t=an+r$, where $r=0$ for the first part of the lemma.
  We expand $f(t)$ as in~\eqref{eq:ft} and regard the main term as coming from $e = 1$.
  The function $n\mapsto w(an+r)$ is a triangle with integral $L/a$ and variation $2$.
  Hence the term $e=1$ gives $L/a+[[1]]$ by Lemma~\ref{lem:var}.
  For $e>1$ coprime to $a$,
  \[
    \kron{an+r}{e}=\kron{a}{e}\kron{n+\bar a r}{e},
    \qquad a\bar a\equiv1\bmod e.
  \]
  The function $n\mapsto w(a(n-\bar ar)+r)$ is again a triangle; applying Lemma~\ref{lem:smooth} with the
  primitive character $\kron{\cdot}{e}$ bounds the term by $\sqrt e$.
  If $(a,d_1)=1$, every $e\mid d_1$ is coprime to $a$ and this bound applies to each $e>1$.
  If $r=0$, the terms with $(a,e)>1$ vanish, as then $\kron{an}{e}=0$ for all $n$, and the bound applies to
  the rest.
  In both cases, counting the error $1$ from $e=1$ as $\sqrt1$, the total error is at most
  \begin{equation}\label{eq:sumroots}
    \sum_{e\mid d_1}\sqrt e
      =\prod_{\ell\mid d_1}(1+\sqrt\ell)=\sqrt{d_1}K_d\leq B_d.
  \end{equation}
\end{proof}

Note that this says that our estimate of $F_{a, r}$ is independent of the residue classes $r \bmod a$ with
$(a, d_1) = 1$.
In practice, this means that it's often not necessary to pay attention to particular residue classes in the
analysis below: contributions come equally once the main term dominates the error.

For an odd prime $p$ with $\kron{-d}{p}\ne1$ and any $I$ as above, we write
\begin{equation}\label{eq:Mpdef}
  M_p = M_p(d, I) = \sum_{\substack{t\in I,\ \nu_p(t)=1\\(-d,t)_p=-1}}w(t)f(t)
\end{equation}
for the weighted number of $t\in I$ that are squares modulo $d$ and have an obstruction at $p$ of the simplest
kinds.

\begin{proof}[Proof of Theorem~\ref{thm:single}]
  Let $p$ be an odd prime with $\kron{-d}{p}=-1$, and let $I$ be any interval as above.
  By Lemma~\ref{lemma:inert} the last condition in~\eqref{eq:Mpdef} (that $(-d, t)_p = -1$) follows from the
  others.
  As $w$ vanishes outside $I$,
  \begin{equation}\label{eq:inertcount}
    M_p=F_p-F_{p^2}=\frac{L}{p}(1-1/p) + [[2B_d]]
  \end{equation}
  by Lemma~\ref{lem:progression}.
  Now take $I=(0,d/4)$, so that $L=d/8$.
  For $p\leq T(d)$ (cf.~\eqref{eq:Kd_Td_def}) we have $L/p\geq25B_d/8$ and $1-1/p\geq2/3$, and so $M_p\geq(25/12-2)B_d>0$.

  Hence there is an integer $t$ with $\nu_p(t)=1$ and $w(t)f(t)>0$.
  For this integer, $0<t<d/4$, $t$ is a square modulo $d$, and $t$ is not a norm by Lemma~\ref{lemma:inert}.
  Thus $t\in\witnesses$.
\end{proof}

\begin{remark}
  Theorem~\ref{thm:single} is a close analogue of the inert-prime approach of Jung and Reid~\cite{JR}.
  Almost all the difficulty comes from controlling the number of prime factors.
  The factor $K_d$ is small when $d$ has few prime factors.
  When $K_d$ is large, $d$ has many small prime factors, and thus many ramified prime candidates.
  This tension is what allows our overall proof strategy to succeed.
\end{remark}

\section{2-adic and Ramified Cases}\label{sec:ramified}

When $2$ does not split in $\QQ(\sqrt{-d})$, or when an odd prime divides $d$, it suffices to find an integer
$t \in (0, d/4)$ that is a square modulo $d$ and which lies in a prescribed set of congruence classes.

For $d \not \equiv 7 \bmod 8$, let
\[
  \mathcal{S}(d)=\{s\in(\ZZ / 8 \ZZ)^\times : (-d,2s)_2=-1\}.
\]
This is well defined by~\eqref{eq:twohilbert}, and the direct computations
in the proofs of Lemma~\ref{lemma:2adic_oddd} (for odd $d$) and Lemma~\ref{lemma:2adic_evend} (for even $d$)
determine it:
\[
  \begin{array}{c|ccc|cccc}
    d&1\bmod8&3\bmod8&5\bmod8&2\bmod16&6\bmod16&10\bmod16&14\bmod16\\ \hline
    \mathcal S(d)&\{3,7\}&\{1,3,5,7\}&\{1,5\}&\{5,7\}&\{1,7\}&\{1,3\}&\{3,5\}
  \end{array}
\]
We need only one class.

\begin{theorem}\label{thm:dyadic}
  Let $d\geq5$ be squarefree, $d\not\equiv7\bmod8$.
  If $\sqrt d>128K_d$, then there is $t=2u\in\mathcal D(d)$ with $u$ odd and $u\bmod8\in\mathcal S(d)$.
\end{theorem}

\begin{proof}
  Pick any $s\in\mathcal S(d)$.
  As $16$ is coprime to $d_1$, Lemma~\ref{lem:progression} gives, for any interval $I$ as in
  Section~\ref{sec:inert},
  \begin{equation}\label{eq:dyadic}
    F_{16,2s} = \sum_{t\equiv 2s\bmod16} w(t)f(t)
    = L/16 + [[ B_d ]].
  \end{equation}
  For $I=(0,d/4)$ the main term is $d/128$, which exceeds
  $B_d=\sqrt dK_d$ by hypothesis.
  Hence there is $t\equiv2s\bmod16$ with $0<t<d/4$ and $f(t)>0$.
  Then $t=2u$ with $u\equiv s\bmod8$, and $t$ is not a norm by Lemmas~\ref{lemma:2adic_oddd}
  and~\ref{lemma:2adic_evend}.
\end{proof}

\begin{theorem}\label{thm:ramified}
  Let $d\geq5$ be squarefree.
  Let $p\mid d$ be an odd prime with $d'=d/p$.
  If $p\leq T(d)$, then there is $t=pu\in\mathcal D(d)$ with $\kron{d'u}{p}=-1$.
\end{theorem}

\begin{proof}
  We again start with an arbitrary interval $I$ as in Section~\ref{sec:inert}.
  By Lemma~\ref{lemma:odd_ramified}, the quantity $M_p$ of~\eqref{eq:Mpdef} is the sum of $w(t)f(t)$ over the
  integers $t=pu$ for which $\kron{d'u}{p}=-1$.
  This latter condition has indicator function represented by
  \[
    \frac12\left(\indic_{p\nmid u}-\kron{d'}{p}\kron{u}{p}\right),
  \]
  where we recall that $p \nmid d'$ as $d$ is squarefree.
  The factor corresponding to $p$ in the product expression $f(t) = \prod_{\ell \mid d_1} (1 +
  \kron{t}{\ell})$ (cf.~\eqref{eq:ft}) for $f(pu)$ is $1$, so that
  $f(pu)=\sum_{e\mid d_1/p}\kron{p}{e}\kron{u}{e}$.
  Thus
  \begin{equation}\label{eq:2mp_mid}
    2M_p=\sum_{e\mid d_1/p}\kron{p}{e}
    \bigg[\sum_{p\nmid u}w(pu)\kron{u}{e}
     -\kron{d'}{p}\sum_u w(pu)\kron{u}{pe}\bigg].
  \end{equation}

  The first sum in the bracketed expression can be written as
  \[
    \sum_{p \nmid u} w(pu) \kron{u}{e} = \sum_u w(pu)\kron{u}{e}-\kron{p}{e}\sum_u w(p^2u)\kron{u}{e}.
  \]
  Both $u\mapsto w(pu)$ and $u\mapsto w(p^2u)$ are triangles, with integrals $L/p$ and $L/p^2$, respectively.
  For $e=1$ we get the main term $(L/p)(1-1/p)$ with an error of at most $2$, by Lemma~\ref{lem:var}.
  For $e>1$ these two sums have absolute value at most $2\sqrt e$, by Lemma~\ref{lem:smooth}.

  For the second sum in the bracketed expression, note that $\kron{\cdot}{pe}$ is a primitive character, as
  $pe$ is odd and squarefree (and we note that $p\nmid e$ because $e\mid d_1/p$).
  This sum therefore has absolute value at most $\sqrt{pe}$, even for $e=1$.
  The total error in~\eqref{eq:2mp_mid} is therefore at most
  \[
    (2+\sqrt p)\sum_{e\mid d_1/p}\sqrt e
    =\frac{2+\sqrt p}{1+\sqrt p}\sqrt{d_1}K_d
  \]
  by~\eqref{eq:sumroots}.
  Consequently
  \begin{equation}\label{eq:ramcount}
    M_p
    =
    \frac{L}{2p}(1-1/p)
    +\left[\left[\frac{2+\sqrt p}{2(1+\sqrt p)}\sqrt{d_1}K_d\right]\right]
    =
    \frac{L}{2p}(1-1/p)
    + [[ B_d ]],
  \end{equation}
  where the last equality comes from bounding the error through $2+\sqrt p<2(1+\sqrt p)$ and $d_1\leq d$.

  Now take $I=(0,d/4)$.
  For $L=d/8$ and $p\leq T(d)$ the main term is at least $(25B_d/16)(2/3)=25B_d/24$.
  Hence $M_p>0$, and there is $t=pu$ with $0<t<d/4$, $f(t)>0$ and $\kron{d'u}{p}=-1$.
  Lemma~\ref{lemma:odd_ramified} completes the proof.
\end{proof}

Together these two theorems prove Theorem~\ref{thm:count}.

\begin{corollary}\label{cor:Mp}
  Let $I\subseteq(0,d/4)$ be any interval as in Section~\ref{sec:inert}, let $p$ be an odd prime with
  $\kron{-d}{p}\ne1$, and let $M_p$ be as in~\eqref{eq:Mpdef}.
  If $L/p\geq13B_d$, then
  \[
    M_p\geq L/(4p).
  \]
\end{corollary}
\begin{proof}
  If $p\nmid d$, then~\eqref{eq:inertcount} and $1-1/p\geq2/3$ give $M_p\geq(2/3-2/13)L/p=20L/(39p)$.
  If $p\mid d$, then~\eqref{eq:ramcount}, whose error is at most $B_d$, gives
  $M_p\geq(1/3-1/13)L/p=10L/(39p)$.
  Both exceed $L/(4p)$.
\end{proof}

\section{Thresholds and Bookkeeping}\label{sec:bookkeeping}

Theorems~\ref{thm:single} and~\ref{thm:count} apply for certain ranges of $d$ and for certain primes $p$
satisfying certain inequalities.
In this section we assemble these into uniform ranges.
We first remove the dependence on $K_d$.
The function
\[
  h(x)=\frac{\log(1+x^{-1/2})}{\log x}
\]
is positive and decreasing for $x>1$, and $1+\ell^{-1/2}=\ell^{h(\ell)}$.
In particular, if every odd prime factor of $d$ is at least $q$, then
\begin{equation}\label{eq:Kdh}
  K_d\leq d^{h(q)}.
\end{equation}
In general, as $h(13)<1/10$, each prime $\ell\geq13$ contributes a factor at most $\ell^{1/10}$ to $K_d$, and
therefore
\begin{equation}\label{eq:Kdcrude}
  K_d\leq d^{1/10}\prod_{\ell=3,5,7,11}
        \frac{1+\ell^{-1/2}}{\ell^{1/10}}
      <2.03d^{1/10}.
\end{equation}
Here each of the four factors exceeds $1$, so that the bound holds whether or not these primes divide $d$, and
their product is $2.0225\ldots < 2.03$.

\begin{theorem}\label{thm:notseven}
  Every squarefree $d\geq10^7$ with $d\not\equiv7\bmod8$ admits a
  witness, hence a closed embedded orientable totally geodesic surface.
\end{theorem}
\begin{proof}
  By~\eqref{eq:Kdcrude} we have $\sqrt d/K_d>d^{2/5}/2.03\geq10^{2.8}/2.03>310$, so that $\sqrt d>128K_d$.
  Now Theorem~\ref{thm:dyadic} completes the proof.
\end{proof}

\subsection{Moduli where \texorpdfstring{$d \equiv 7 \bmod 8$}{d is 7 modulo 8}}\label{sec:seven}

Let $d\equiv7\bmod8$ be squarefree.
Then $-d$ is a fundamental discriminant, and the Kronecker symbol $\chi=\kron{-d}{\cdot}$ is a primitive
character of conductor $d$, with $\chi(2)=1$.
We let $p_0$ denote the least prime with $\chi(p_0) \neq 1$.
Thus $p_0$ is odd, and either $\chi(p_0)=-1$ or $p_0$ divides $d$.
Moreover no prime below $p_0$ divides $d$.
Theorems~\ref{thm:single} and~\ref{thm:ramified} give that
\begin{equation}\label{eq:goal}
  p_0 \leq T(d)\quad\text{implies that $d$ admits a witness}.
\end{equation}
This is our new goal: determine bounds and determine when $p_0 \leq T(d)$.

\begin{lemma}\label{lem:primes}
  Let $d\equiv7\bmod8$ be squarefree and $\chi=\kron{-d}{\cdot}$.
  Put
  \[
    P(y)=\sum_{\substack{\ell\leq y\\ \chi(\ell)\ne1}}\frac1\ell,
  \]
  where the sum ranges over primes.
  For $X>0$ let $w_X$ be the triangle of height one on $(0,2X)$, and write
  $C(X)=|\sum_n w_X(n)\chi(n)|$. For $286\leq y<2X$,
  \begin{equation}\label{eq:P}
    \frac{X-1-C(X)}{2X}
    \leq P(y)+\log\frac{\log(2X)}{\log y} + \frac1{\log^2 y}+\frac{4\cdot1.25506}{3\log(2X)} .
  \end{equation}
\end{lemma}
\begin{proof}
  By Lemma~\ref{lem:var}, $\sum_n w_X(n)\geq X-1$. As $\chi$ is
  completely multiplicative, an integer $n\geq1$ with $\chi(n)\ne1$ has
  at least one prime factor $\ell$ with $\chi(\ell)\ne1$.
  As $0\leq1-\chi(n)\leq2$, it follows that
  \[
    X-1-C(X)
    \leq\sum_{n\geq1} w_X(n)(1-\chi(n))
    \leq 2\sum_{\substack{\ell<2X\\\chi(\ell)\ne1}}
                    \sum_{m\geq1} w_X(\ell m).
  \]
  We would like to apply Lemma~\ref{lem:var} to the inner sum, giving $X/\ell + [[1]]$, but this error is too
  large for our current purpose.
  Instead we again use the connection between triangle weights and $\sinc^2$ (as used implicitly in the proof
  of Lemma~\ref{lem:smooth}).
  The Fourier transform of $w_X$ has absolute value $X\bigl(\sin(\pi X\xi)/(\pi X\xi)\bigr)^2$, which is at
  most $1/(\pi^2X\xi^2)$.
  Recalling that $w_X(\ell m)=0$ when $m\leq0$, we see that Poisson summation gives
  \begin{equation}\label{eq:multiples}
    \sum_{m\geq1}w_X(\ell m)
     =\sum_{m\in\ZZ}w_X(\ell m)
     =\frac1\ell\sum_{k\in\ZZ}\widehat{w_X}(k/\ell)
     \leq\frac X\ell+\frac1\ell
           \sum_{k\ne0}\frac{\ell^2}{\pi^2X k^2}
     =\frac X\ell+\frac{\ell}{3X}.
  \end{equation}
  Dividing by $2X$, we obtain
  \[
    \frac{X-1-C(X)}{2X}\leq P(2X)+\frac1{3X^2}\sum_{\ell<2X}\ell.
  \]
  We do not require tight bounds here and instead use the trivial bound $\sum_{\ell<2X}\ell\leq2X\pi(2X)$.
  To make all constants explicit, we apply the explicit prime number theorem bounds of Rosser and
  Schoenfeld~\cite[(3.6), (3.17) and (3.18)]{RS},
  \begin{align*}
    \pi(z)&<1.25506 z/\log z \qquad(z>1),\\
    \sum_{y<\ell\leq2X}\frac1\ell
     &\leq\log\frac{\log(2X)}{\log y}+\frac1{2\log^2(2X)}
           +\frac1{2\log^2 y}
     \qquad(2X>y\geq286).
  \end{align*}
  As $\log(2X)>\log y$, the last two terms are together at most $1/\log^2y$.
  This proves~\eqref{eq:P}.
\end{proof}

\begin{corollary}\label{cor:smallprime}
  If $d\equiv7\bmod8$ is squarefree and $d\geq10^{17}$, then $P(\sqrt d/32)>0.02$.
  In particular, the least prime $p_0$ with $\kron{-d}{p_0} \neq 1$ satisfies $p_0\leq\sqrt d/32$.
\end{corollary}

\begin{proof}
  Take $X=6\sqrt d$ and $y=\sqrt d/32$ in Lemma~\ref{lem:primes}.
  Observe that $286\leq y<2X$.
  The rest is basic bounds, but explicitly:
  Lemma~\ref{lem:smooth} gives $C(X)\leq\sqrt d$, as $\chi$ is primitive
  modulo $d$.
  Hence the left side of~\eqref{eq:P} is at least $(5/12-1/(12\sqrt d))>0.416$.
  Since $2X=384y$, each of the three terms after $P(y)$ decreases as $d$ grows.
  At $d=10^{17}$ they are less than $0.3145$, $0.0039$ and $0.0760$, with sum less than $0.395$.
  Hence $P(y)>0.416-0.395>0.02$ and there is a prime $\ell\leq y$ with $\chi(\ell)\ne1$.
\end{proof}

\begin{theorem}\label{thm:large}
  Every squarefree $d\equiv7\bmod8$ with $d\geq10^{17}$ admits a witness.
\end{theorem}
\begin{proof}
  We show that $p_0 \leq T(d)$, or equivalently that $25p_0 K_d\leq\sqrt d$.
  This will establish the goal~\eqref{eq:goal}.
  There are three cases.

  If $p_0\leq251$, then $d^{2/5}\geq10^{6.8}>12739>25\cdot251\cdot2.03$, and~\eqref{eq:Kdcrude} gives
  $25p_0K_d<25\cdot251\cdot2.03\,d^{1/10}<d^{2/5}d^{1/10}=\sqrt d$.

  If $p_0>251$, then every prime factor of $d$ is at least $257$, and $K_d\leq d^{0.011}$ by~\eqref{eq:Kdh}
  (where we compute that $h(257)<0.011$).
  If in addition $p_0\leq d^{0.4}$, then $25p_0K_d\leq25d^{0.411}\leq\sqrt d$, since $d^{0.089}\geq10^{1.5}>25$.

  Otherwise $p_0>d^{0.4}$.
  Every prime factor of $d$ is at least $p_0$, so that $d$ has at most two prime factors and
  $K_d\leq(1+d^{-0.2})^2\leq(1+10^{-3.4})^2<1.01$.
  Corollary~\ref{cor:smallprime} gives $p_0\leq\sqrt d/32$, and $25\cdot1.01<32$.
\end{proof}

\begin{remark}
  The broad intuition for this approach, and the approach in Lemma~\ref{lem:primes}, builds on
  Trevi\~{n}o~\cite{Trevino} and the classic Vinogradov trick: assume that there are no small primes of the
  desired kind and derive a contradiction from two estimates of a sum.
  If one restricts to only inert primes, then one must remove ramified primes by doing something analogous to
  removing dilations of the character sum by primes dividing $d$.
  The quality of the resulting bounds is much worse for smooth $d$.
\end{remark}

\subsection{Verification through negative pseudosquares}\label{sec:negative}

For $y\geq3$ let $N_y$ be the least positive integer $n\equiv7\bmod8$ with $\kron{-n}{\ell}=1$ for every odd
prime $\ell\leq y$.
These are precisely \emph{negative pseudosquares}.
We continue to let $p_0$ denote the least prime for which $\kron{-d}{p_0} \neq 1$ (with implicit dependence on
$d$).
If $d\equiv7\bmod8$ and $d<N_y$, then $p_0$ satisfies $p_0\leq y$ by the minimality of $N_y$.

We can use precomputed tables of negative pseudosquares to handle the gap between Theorem~\ref{thm:direct} and
Theorem~\ref{thm:large}: squarefree $d \equiv 7 \bmod 8$ with $d < 10^{18}$.

\begin{theorem}\label{thm:middle}
  Every squarefree $d\equiv7\bmod8$ with $10^7\leq d<10^{18}$ admits a witness.
\end{theorem}

\begin{proof}
  We again show that $25p_0 K_d\leq\sqrt d$, where $p_0$ is the least prime with $\kron{-d}{p_0} \neq 1$,
  establishing the goal~\eqref{eq:goal}.
  Our strategy is to consider different possible $p_0$.
  A larger $p_0$ has two effects: it increases the multiple of $25 k_d$ in the goal, but it decreases the
  power of $d$ in the bound $K_d \leq d^{h(p_0)}$ from~\eqref{eq:Kdh}.
  On the other hand, a larger $p_0$ \emph{should} also correspond to larger $d$; intuitively each character
  value $\kron{-d}{\ell}$ is approximately random and so $d$ should grow roughly exponentially with $p_0$.

  For example, suppose $p_0 \in [3, 11]$ and $d \geq 10^7$.
  Then~\eqref{eq:Kdcrude} shows that $K_d \leq 2.03 d^{0.1}$, and hence
  \begin{equation}\label{eq:table_ref_trivial}
    25 p_0 K_d / \sqrt{d} \leq 25 \cdot 11 \cdot 2.03 / d^{0.4} < 0.885,
  \end{equation}
  implying that $25 p_0 K_d \leq \sqrt{d}$.
  (We have used that $p_0 \leq 11$ and $d \geq 10^7 \implies d^{-0.4} \leq 0.0015848\ldots$).
  If $p_0 \in [13, 23]$ and $d \geq 10^7$, then~\eqref{eq:Kdh} shows that $K_d \leq d^{h(13)} \leq d^{0.096}$
  (as $h(13) = 0.09543\ldots < 0.096$).
  Thus
  \begin{equation}\label{eq:table_ref}
    25 p_0 K_d / \sqrt{d} \leq 25 \cdot 23 \cdot d^{0.096} / \sqrt{d}
    \leq
    575 / d^{0.5 - 0.096},
  \end{equation}
  and for $d \geq 10^7$ we have $d^{0.5 - 0.096} \geq 672.97\ldots > 672 > 575$.
  
  These two examples show that if $10^7 \leq d < 10^{18}$ and $p_0 \in [3, 23]$, then $d$ admits a witness.
  To complete the proof we need to understand how large $p_0$ can be for $d < 10^{18}$.
  For this, we appeal to negative pseudosquare tables in Lukes~\cite[Tables 6.2 and 6.22]{Lukes}.
  We will only need three values:
  \begin{equation}\label{eq:lukes}
    \begin{array}{c|r}
      y&N_y\\ \hline
      67&98538359 \approx 9.8 \cdot 10^7\\
      83&508095719 \approx 5.1 \cdot 10^8\\
      251&1116971853972029831 \approx 1.1 \cdot 10^{18}
    \end{array}
  \end{equation}
  We can use this in the following form: if $p_0 > 251$, then this table implies that $d > 1.1 \cdot 10^{18}$.
  Thus this table shows that it is sufficient to consider $p_0 \in [3, 251]$.

  We organize the remaining verification into a table.
  Each row in this table treats $d \geq D$ for primes $p_0$ in the indicated range.
  For each row we compute the data as in~\eqref{eq:table_ref_trivial} and~\eqref{eq:table_ref}: we write the
  $c$ and $\alpha$ coming from equations~\eqref{eq:Kdh} and~\eqref{eq:Kdcrude} for $K_d \leq c d^\alpha$.
  We will only use the trivial $\alpha = 0.1$ in the first row.
  For all other rows, we take $\alpha = h(p_0)$ for the minimal $p_0$ in the row
  (and here, we take three decimal places and round up).
  Then we give the resulting bounds for $25 c p_{\textup{max}}$ and $D^{0.5 - \alpha}$ (where
  $p_{\textup{max}}$ is the largest $p_0$ in that range) and verify that the former is smaller than the
  latter.
  This implies that $25p_0K_d\leq25c\,p_{\max}d^\alpha<\sqrt d$ for $d\geq D$.
  \[
  \begin{array}{c|rcc|rr}
    p_0&D&c&\alpha&25 c\, p_{\max}&
       \lfloor D^{1/2-\alpha}\rfloor\\ \hline
    3\text{--}11   &10^7&2.03&.100&558.25&630\\
    13\text{--}23  &10^7&1&.096&575&672\\
    29\text{--}41  &10^7&1&.051&1025&1389\\
    43\text{--}67  &10^7&1&.038&1675&1713\\
    71\text{--}83  &9\cdot10^7&1&.027&2075&5785\\
    89\text{--}251 &5\cdot10^8&1&.023&6275&14106
  \end{array}
  \]
  The first two rows encode the two examples above.
  The last two rows use the three values from~\eqref{eq:lukes}:
  if $p_0 > 251$, then $d > 1.1 \cdot 10^{18}$ and is therefore beyond the range of consideration.
  Simple bounds and the two subdivisions for $p_0 \in [71, 83]$ (forcing $d > 9 \cdot 10^7$) and $p_0 \in [89, 251]$ (forcing $d
  > 5 \cdot 10^8$) are sufficient to cover every $d$ in the theorem.
\end{proof}

\begin{remark}
  Using the general bounds, without knowledge of lower bounds for $d$ depending on $p_0$, breaks at
  $p_0 = 89$.
  In this case, applying~\eqref{eq:Kdh} to the prime $89$ would give
  $25 c p_0 = 25 \cdot 89 = 2225$, $h(89) = 0.022445\cdots$, and $(10^7)^{1/2 - h(89)} \approx 2202.3$.
  Our proof relies on the savings from knowing a nontrivial lower bound for $d$ having $p_0 \geq 89$.
\end{remark}

The negative pseudosquare tables appear in the PhD thesis of Lukes~\cite{Lukes}.
We have not verified the pseudosquare table computation, but we did independently verify
Theorem~\ref{thm:middle} by direct computation.

\begin{proposition}[Computational Verification of Small Inert Primes]\label{prop:computation}
  \begin{enumerate}
    \item
      For every squarefree $d$ with $5\leq d<10^{12}$ and where $d$ is not in the claimed exceptions
      ($d\notin\exceptions$), there is an odd prime $\ell\leq T(d) = \sqrt d/(25K_d)$ with
      $\kron{-d}{\ell}=-1$, or $\witnesses$ has an element $t\leq4399$.
      For the $42$ elements $d\geq5$ of $\exceptions$, the set $\witnesses$ is empty.
    \item
      There is no integer $n$ with $10^{11}\leq n<10^{18}$ and $4\nmid n$ such that $\kron{-n}{\ell}\ne-1$ for
      every odd prime $\ell\leq409$.
  \end{enumerate}
\end{proposition}

\begin{proof}
  These are the results of two computations.\footnote{See Appendix~\ref{sec:code} for descriptions and links
  to code associated to this paper.}

  \emph{The first computation.}
  We examine every squarefree $d$ with $5 \leq d < 10^{12}$ individually, in two stages.
  The first stage looks for a small inert prime and the second searches for a witness directly.

  We process consecutive intervals $[a, b)$ of $2^{18}$ integers.
  Sieving by every prime $\varpi$ with $\varpi^2 < b$ identifies the squarefree $d$ in the interval and
  factors each of them: after dividing out the primes found by the sieve, what remains of $d$ is $1$ or a
  single prime $q$ with $q^2 \geq b$.

  In the first stage we find the least odd prime $\ell$ with $\kron{-d}{\ell} = -1$ and try to prove that
  $\ell \leq T(d)$.
  (If the least such prime exceeds $T(d)$, then so does every other.)
  The Legendre symbol is computed in integer arithmetic.
  The inequality is not a statement about integers, as $K_d$ is irrational.
  We write it as
  \[
    {(25 \ell)}^2 K_d^2 \leq d
  \]
  and prove it in ball arithmetic with Arb~\cite{Arb}, in which every real number is represented by an
  interval that contains it and every rounding error is accounted for.
  Each factor $1 + \varpi^{-1/2}$ of $K_d$ is such an interval, with $64$ bits of precision, and the prime
  $\ell$ is accepted only if the interval obtained for ${(25\ell)}^2 K_d^2 - d$ contains no positive number.
  For the factor of the large prime $q$ we first use the bound $1 + q^{-1/2} \leq 1 + b^{-1/4}$, which is
  computed once for each interval $[a, b)$.
  Only if this does not prove the inequality do we compute $1 + q^{-1/2}$ itself and try again.
  Ordinary floating point arithmetic is used at a single point: the search for $\ell$ stops at an
  approximation to $T(d)$, enlarged by the factor $1 + 10^{-6}$.
  This approximation never causes a prime to be accepted.
  A value of $d$ for which no prime is accepted passes to the second stage, whatever the reason.

  In the second stage we factor $d$ by trial division and try $t = 1, 2, 3, \ldots$ in turn for as long as
  $4t < d$.
  We discard $t$ if $\kron{t}{\varpi} = -1$ for some odd prime $\varpi \mid d$, as then $t$ is not a square
  modulo $d$.
  Otherwise we evaluate the Hilbert symbol ${(-d, t)}_\varpi$ at every prime $\varpi \mid 2dt$
  using~\eqref{eq:twohilbert} and~\eqref{eq:oddhilbert}.
  The symbol is $1$ at every other prime and at the real place, so by Lemma~\ref{lem:hasse} the first $t$
  for which some symbol is $-1$ is the least element of $\witnesses$, and if there is no such $t$ then
  $\witnesses$ is empty.
  This stage uses integer arithmetic only.

  For every squarefree $d$ in the range, either the first stage accepted a prime, or the second stage found
  a witness $t \leq 4399$, or $d$ is one of the $42$ elements of $\exceptions$ with $d \geq 5$ and the second
  stage found no witness.

  \emph{The second computation.}
  We used the doubly focused enumeration of Section~\ref{sec:doubly}, with the local conditions
  $n\bmod8\in\{1,2,3,5,6,7\}$ and $\kron{-n}{\ell}\ne-1$ for the $79$ odd primes $\ell\leq409$, on the
  intervals $[10^{11},10^{16})$ and $[10^{16},10^{18})$.
  It uses integer arithmetic only, and it found no such $n$.

  The two computations together took about $70$ core-hours on an Apple M4 Max laptop.
\end{proof}

\begin{remark}
  The number $4399$ bounds the witnesses found by search for those $d$ that have no inert prime below
  the threshold.
  It is not a bound for the least witness of every $d<10^{12}$.
\end{remark}

\begin{proof}[Second proof of Theorem~\ref{thm:middle}]
  Let $d$ be squarefree with $10^7\leq d<10^{18}$, in any residue class modulo $8$.
  If $d<10^{12}$, then $d\notin\exceptions$, and Proposition~\ref{prop:computation}(1) guarantees a witness,
  either directly or by Theorem~\ref{thm:single}.

  If $d\geq10^{11}$, then $4\nmid d$ as $d$ is squarefree, and Proposition~\ref{prop:computation}(2) with
  $n=d$ gives an odd prime $\ell\leq409$ with $\kron{-d}{\ell}=-1$.
  By~\eqref{eq:Kdcrude},
  \[
    T(d)>\frac{d^{2/5}}{25\cdot2.03}\geq\frac{10^{4.4}}{50.75}>494 > 409 \geq \ell,
  \]
  and Theorem~\ref{thm:single} completes the proof.
\end{proof}

\subsection{Proofs of Theorem~\ref{thm:direct} and Theorem~\ref{thm:arithmetic}}

\begin{proof}[Proof of Theorem~\ref{thm:direct}]
  Let $d\geq5$ and let $t$ be a square modulo $d$ with $0<t<d/4$.
  The only primes we need to check for a local obstruction are the odd primes dividing $t$.
  Indeed, an odd prime $\ell$ dividing $d$ but not $t$ gives $(-d,t)_\ell=\kron{t}{\ell}=1$
  by~\eqref{eq:oddhilbert}, the symbol is $1$ at the odd primes not dividing $dt$ and at the real place, and
  so by the product formula for the Hilbert symbol~\cite[Chapter III, \S2, Theorem 3]{Serre} the symbol at $2$
  is the product of the symbols at the odd primes dividing $t$.

  The upper bound is $10^7$, which is small enough to compute directly.
  In short, \emph{we just do it}.
  For each squarefree $1 \leq d \leq 10^7$, and for every $t$ with $t < d/4$, we test (in order) whether $t$
  is a square mod $d$, and then directly compute the Hilbert symbols $(-d, t)_p$ for all odd primes $p \mid t$
  using~\eqref{eq:oddhilbert} and~\eqref{eq:ramifiedall}.
  (Our implementation is in \texttt{direct\_search} and is referenced in Appendix~\ref{sec:code}).

  Of the $\numprint{6079291}$ squarefree integers tested, exactly the $45$ elements of $\exceptions$ have no
  witness.
  The largest least witness is $5183$, attained at $d=\numprint{6077111}$.
\end{proof}

\begin{proof}[Proof of Theorem~\ref{thm:arithmetic}]
  Theorem~\ref{thm:direct} resolves $d \leq 10^7$ and gives the list of all values with no known witnesses.
  Theorem~\ref{thm:notseven} shows that all $d > 10^7$ with $d \not \equiv 7 \bmod 8$ have witnesses (for
  2-adic reasons).
  Theorem~\ref{thm:large} shows that all $d > 10^{17}$ with $d \equiv 7 \bmod 8$ have a witness, and the
  negative-pseudosquare proof in Theorem~\ref{thm:middle} shows that for $d \equiv 7 \bmod 8$ with $10^7 < d <
  10^{18}$, there are witnesses.
  (Alternatively, Proposition~\ref{prop:computation} computationally shows that there are witnesses in that
  range as well).
\end{proof}

It remains to prove that the values $\{ 10, 21, 26, 34 \}$ have a surface even though there is no witness, and
to show that the $d$ in $\nosurface$ truly have no surface.
We turn to these now.

\section{Values without a Witness}\label{sec:nonexistence}

By Theorem~\ref{thm:arithmetic}, the squarefree $d$ that admit no witness are the $45$ elements of the
set $\exceptions$ in
\begin{equation}
  \exceptions =\left\{\begin{array}{@{}rrrrrrrrr@{}}
      1 &   2 &   3 &   5 &   6 &   7 &  10 &  11 &  14 \\
     15 &  17 &  19 &  21 &  23 &  26 &  31 &  34 &  35 \\
     39 &  41 &  47 &  51 &  55 &  59 &  71 &  79 &  87 \\
     95 & 111 & 119 & 131 & 143 & 159 & 167 & 191 & 215 \\
    231 & 239 & 287 & 311 & 359 & 479 & 551 & 671 & 719
  \end{array}\right\}.
\end{equation}
In this section we determine, for each of them, whether $\Omega_d$ contains a closed embedded totally
geodesic surface.
We use the ``generalized witness'' approach in Proposition~\ref{prop:content} to show that there are surfaces
for $d = 10$, $21$, $26$ and $34$.

For the other $41$ values there is no such surface, and we prove this in the rest of the section.
Our proof here is again computational, but of a different nature than the other computations described in this
paper.
We show that a surface would come from a particular set of Hermitian forms, and for every such form we
produce an element of $\SL_2(\OO_d)$ that shows it does not produce an embedding.

\subsection{Four values with surfaces}\label{ssec:surfaces_no_witnesses}

We now prove Corollary~\ref{cor:four} and show that $d \in \{ 10, 21, 26, 34 \}$ each have generalized
witnesses from Proposition~\ref{prop:content}.

\begin{table}[ht]
\centering
\begin{tabular}{@{}rrlrrr@{}}
\toprule
$d$ & $K$ & $(a,\ B,\ c)$ & $D$ & $K^2/4$ & $p$\\
\midrule
$10$ & $10$ & $(10,\ 5+3\sqrt{-10},\ 10)$ & $15$ & $25$ & $3$\\
$21$ & $14$ & $(14,\ 7+3\sqrt{-21},\ 14)$ & $42$ & $49$ & $3$\\
$26$ & $26$ & $(26,\ 13+5\sqrt{-26},\ 26)$ & $143$ & $169$ & $11$\\
$34$ & $34$ & $(34,\ 17+10\sqrt{-34},\ 102)$ & $221$ & $289$ & $13$\\
$34$ & $34$ & $(34,\ 17+13\sqrt{-34},\ 170)$ & $255$ & $289$ & $3$\\
$34$ & $68$ & $(68,\ 13\sqrt{-34},\ 68)$ & $1122$ & $1156$ & $3$\\
\bottomrule
\end{tabular}
\caption{Hermitian forms satisfying the hypotheses of Proposition~\ref{prop:content}, with a prime $p$ at
which $(-d,D)_p=-1$.}\label{tab:content}
\end{table}

Table~\ref{tab:content} lists Hermitian forms to which Proposition~\ref{prop:content} applies.
In each row $d\equiv1$ or $2\bmod4$, so that $\OO_d=\ZZ[\sqrt{-d}]$, and the hypothesis on
$B=b_0+b_1\sqrt{-d}$ is that $K$ divides $2b_0$ and $2db_1$.
One can directly verify this, that $K$ divides $a$ and $c$, that $D=b_0^2+db_1^2-ac$, and that $0<4D<K^2$.
In the last column is a prime $p$ with $(-d,D)_p=-1$ (computable via Lemma~\ref{lemma:inert} or
Lemma~\ref{lemma:odd_ramified}), so that $D$ is not of the form
$\alpha^2+d\beta^2$ and the surface is closed.

This concludes the proof of the corollary.

\subsection{The remaining values}

It remains to prove the other half of Theorem~\ref{thm:main}: for each of the $41$ values $d\in\nosurface$,
the orbifold $\Omega_d$ contains no closed embedded totally geodesic surface, orientable or not.

For five of them, we can appeal to the literature (and note this here for completeness).
For $d=1,2,3,7,11$ the statement follows from a theorem of Menasco~\cite{Menasco}, because $\Omega_d$ is
finitely covered by the complement of an alternating link~\cite{Hatcher}.
Indeed, the preimage in the link complement of a closed embedded totally geodesic surface in $\Omega_d$,
orientable or not, is a closed embedded totally geodesic surface.
It is orientable, since a closed surface embedded in the complement of a link in the $3$-sphere is two-sided,
and it is incompressible.
As explained in~\cite[Section 2.3]{JR}, Menasco's theorem excludes such surfaces.

We use this for $d=1$ and $d=3$.

For the remaining values, our method relies on a chain of reasoning that reduces to a finite check.
We briefly summarize the strategy: the idea is that every closed surface comes from a primitive Hermitian form
$A$ with an associated indefinite quadratic form $Q_A$ on $\OO_d^2$.
For geometric reasons, $Q_A$ coming from closed, embedded surfaces cannot take small values.
But an indefinite quadratic form in four variables (each of the two $\OO_d$ coordinates contributes $2$,
giving four variables over $\ZZ$) represents any integer that it represents locally, and local reasons suggest
that $Q_A$ \emph{usually} takes on many small values.
Avoiding small integers reduces to checking potential behaviors of ramified primes, and one can quantify how
the imposed constraints relate to sizes of values.
Ultimately we show that a closed embedded surface would come from a Hermitian form in an explicit finite list,
and computationally check the list: for every form in the list we exhibit an element of $\SL_2(\OO_d)$ that
moves its plane to a plane crossing it.

\subsection{Forms, planes and the pairing}

Write $\Gamma=\SL_2(\OO_d)$.
A \emph{form} is a Hermitian matrix $A=\left(\begin{smallmatrix}a&B\\ \overline B&c\end{smallmatrix}\right)$
with $a,c\in\ZZ$, $B\in\OO_d$ and $D(A)=\lvert B\rvert^2-ac>0$.
It is \emph{primitive} if $A/m$ is not of this kind for any integer $m>1$.
We write $Q_A(\zeta)=\zeta^*A\zeta$ for $\zeta\in\OO_d^2$, and $A\cdot\gamma=\gamma^*A\gamma$ for
$\gamma\in\Gamma$, so that $Q_{A\cdot\gamma}(\zeta)=Q_A(\gamma\zeta)$.
For two forms put
\[
  \langle A,A'\rangle=ac'+ca'-\Tr(B\overline{B'}).
\]
This is the polarisation of the determinant, so that
$\langle A,A\rangle=2\det A=-2D(A)$, the pairing is invariant under $\Gamma$,
and $D(A+A')=D(A)+D(A')-\langle A,A'\rangle$.
If $D(A)=D(A')=D$, then $\Tr(A'A^{-1})=-\langle A,A'\rangle/D$.

We gather a few small lemmas about the plane $P_A$ of a form $A$.

\begin{lemma}[{\cite[Section 9.6]{MR}, \cite[Section 3.1]{JR}}]\label{lem:primitiveform}
  Every closed immersed totally geodesic surface in $\Omega_d$ is the image of $P_A$ for a primitive form $A$,
  which is unique up to sign and the action of $\Gamma$.
\end{lemma}

\begin{lemma}[{\cite[Lemma 3.2]{JR}}]\label{lem:crossing}
  Two distinct planes $P_A$, $P_{A'}$ with $D(A)=D(A')=D$ intersect if and only if
  $\lvert\langle A,A'\rangle\rvert<2D$.
  If $\lvert\langle A,A\cdot\gamma\rangle\rvert<2D(A)$ for some $\gamma\in\Gamma$, then the
  surface of $A$ is not embedded.
\end{lemma}

We recall that the surface of $A$ is \emph{embedded} if every translate of $P_A$ by an element of $\Gamma$
either equals $P_A$ or is disjoint from it.

\begin{proof}
  The first assertion is~\cite[Lemma 3.2]{JR}, which is stated there in terms of
  $\Tr(A'A^{-1})=-\langle A,A'\rangle/D$.
  For the second, the plane of $A\cdot\gamma$ is a translate of $P_A$, and $D(A\cdot\gamma)=D(A)$.
  It is distinct from $P_A$: two forms of the same discriminant with the same plane differ by a sign, and
  $A\cdot\gamma\ne\pm A$ because $\langle A,\pm A\rangle=\mp2D(A)$.
  By the first assertion the two planes intersect.
\end{proof}

We also use a partial converse of Lemma~\ref{lemma:jr55}.

\begin{lemma}\label{lem:closedform}
  Let $A$ be a form.
  Then $D(A)$ is of the form $\alpha^2+d\beta^2$ with $\alpha,\beta\in\QQ$ if and only if $Q_A(\zeta)=0$ for
  some nonzero $\zeta\in\OO_d^2$.
  If the surface of $A$ is closed, then neither holds.
\end{lemma}

\begin{proof}
  Write $D=D(A)$ and $Q_A(x,y)=a\lvert x\rvert^2+c\lvert y\rvert^2+\Tr(B\overline xy)$.
  If $a=0$, then $D=\lvert B\rvert^2$ and $Q_A(1,0)=0$, so that both conditions hold.
  Let $a\ne0$.
  Expanding the square gives
  \[
    a\,Q_A(x,y)=\lvert ax+By\rvert^2-D\lvert y\rvert^2 .
  \]
  If $Q_A(x,y)=0$ with $(x,y)\ne0$, then $y\ne0$, as $Q_A(x,0)=a\lvert x\rvert^2$, and
  $D=\lvert(ax+By)/y\rvert^2$ is of the required form.
  Conversely, if $D=\lvert\mu\rvert^2$ with $\mu\in\QQ(\sqrt{-d})$, then $Q_A$ vanishes at $(\mu-B,a)$, and
  hence at a nonzero element of $\OO_d^2$, namely a suitable integer multiple of this vector.

  For the last assertion, suppose that $Q_A(x,y)=0$ with $(x,y)\ne0$.
  The circle of $A$ is the set of $z$ with $Q_A(z,1)=0$, together with $\infty$ if $a=0$, so that it contains
  the point $\xi=x/y$ of $\QQ(\sqrt{-d})\cup\{\infty\}$.
  Such a point is a cusp of $\Gamma$.
  A geodesic ray in $P_A$ ending at $\xi$ leaves every compact subset of $\Omega_d$, since it enters every
  horoball at $\xi$.
  Hence the image of $P_A$ is not compact.
\end{proof}

\subsection{The value bound}

\begin{lemma}\label{lem:parabolic}
  Let $A$ be a form with $D(A)=D$, let $\zeta=(x,y)\in\OO_d^2$ be nonzero, let $I=(x,y)$ be the ideal it
  generates, and let $t\in I^{-2}$.
  Then
  \[
    g_t=\begin{pmatrix}1+txy&-tx^2\\ ty^2&1-txy\end{pmatrix}
  \]
  belongs to $\Gamma$, and $\langle A,A\cdot g_t\rangle=-2D+\lvert t\rvert^2Q_A(\zeta)^2$.
\end{lemma}

\begin{proof}
  The entries of $g_t-1$ lie in $I^{-2}I^2=\OO_d$, and $\det g_t=1$.
  The following computation is valid for any Hermitian matrix $A$ with entries in $\QQ(\sqrt{-d})$.
  For $\zeta=(1,0)$ and any $t\in\QQ(\sqrt{-d})$ we have
  $g_t=\left(\begin{smallmatrix}1&-t\\0&1\end{smallmatrix}\right)$, and a direct computation gives
  $A\cdot g_t=\left(\begin{smallmatrix}a&B-ta\\ \overline B-\overline ta& c'\end{smallmatrix}\right)$ with
  $c'=a\lvert t\rvert^2+c-\Tr(B\overline t)$, whence $\langle A,A\cdot g_t\rangle=a^2\lvert t\rvert^2-2D$.
  In general let $h\in\SL_2(\QQ(\sqrt{-d}))$ have first column $\zeta$.
  Then $h^{-1}g_th=\left(\begin{smallmatrix}1&-t\\0&1\end{smallmatrix}\right)$, because
  $g_t=1+t\zeta\cdot(y,-x)$ and $(y,-x)h=(0,-1)$.
  The pairing is invariant under $\SL_2(\QQ(\sqrt{-d}))$, and $Q_{A\cdot h}(1,0)=Q_A(\zeta)$.
  The general case follows from the special one, applied to $A\cdot h$.
\end{proof}

For a nonzero ideal $I$ of $\OO_d$ let $\mu(I)=\min\{\lvert t\rvert^2:0\ne t\in I^{-2}\}$.
As $1\in I^{-2}$, we have $\mu(I)\leq1$.

\begin{corollary}\label{cor:valuebound}
  Let $A$ be a form whose surface is closed and embedded, and let $\zeta\in\OO_d^2$ be nonzero, generating the
  ideal $I$.
  Then $n=Q_A(\zeta)$ is not zero, the norm of $I$ divides $n$, and $4D(A)\leq\mu(I)n^2\leq n^2$.
\end{corollary}

\begin{proof}
  We have $n\ne0$ by Lemma~\ref{lem:closedform}.
  For $0\ne t\in I^{-2}$ the number $\langle A,A\cdot g_t\rangle=-2D+\lvert t\rvert^2n^2$ exceeds $-2D$, and
  by Lemma~\ref{lem:crossing} it is at least $2D$, as the surface is embedded.
  Finally, in $n=a\lvert x\rvert^2+c\lvert y\rvert^2+\Tr(B\overline xy)$ the numbers $\lvert x\rvert^2$,
  $\lvert y\rvert^2$ and $\overline xy$ lie in $I\overline I$, which is generated by the norm of $I$.
\end{proof}

Thus a closed embedded form cannot take small values.
On the other hand $Q_A$ is an integer-valued quadratic form in four variables, of signature $(2,2)$, and such
a form takes every value that is not excluded locally.

\begin{proposition}[{\cite[Chapter 9, Theorem 1.5]{Cassels}}]
  \label{prop:localglobal}
  Let $Q$ be a nondegenerate indefinite integer-valued quadratic form
  in at least four variables, and let $n\ne0$ be an integer that is
  represented by $Q$ over $\ZZ_p$ for every prime $p$. Then $n$ is
  represented by $Q$ over $\ZZ$.
\end{proposition}

\subsection{Local representation}

Let $A$ be a primitive form with $D=D(A)$. We say that an integer is
\emph{represented at $p$} if it is a value of $Q_A$ on
$(\OO_d\otimes\ZZ_p)^2$. For $\lambda\in\OO_d\otimes\ZZ_p$ we have
$Q_A(\lambda\zeta)=\lvert\lambda\rvert^2Q_A(\zeta)$.

\begin{lemma}[Unramified primes]\label{lem:unram}
  Let $p$ be unramified in $\QQ(\sqrt{-d})$.
  Then every integer $n\ne0$ is represented at $p$, unless $p$ is inert, $\nu_p(n)$ is odd and $p$ divides
  $D$.
\end{lemma}

\begin{proof}
  % I never like doing this sort of proof.
  Some value of $Q_A$ is a $p$-adic unit $u_0$: this is clear if $p\nmid a$ or $p\nmid c$, and otherwise
  $B\notin p\OO_d$ and $Q_A(1,z)\equiv\Tr(Bz)\bmod p$, which is a unit for some $z$ because the trace form is
  nondegenerate modulo $p$.
  Hence every $u_0\lvert\lambda\rvert^2$ is represented at $p$.
  If $p$ splits, the norms $\lvert\lambda\rvert^2$ are all of $\ZZ_p$.
  If $p$ is inert, they are the elements of even valuation, and this settles the case that $\nu_p(n)$ is even.
  Finally let $p$ be inert with $p\nmid D$.
  A vector $\zeta_0$ with $Q_A(\zeta_0)=u_0$ splits off, and in a suitable basis $Q_A(x,y)=u_0\lvert
  x\rvert^2+u_1\lvert y\rvert^2$, where $u_0u_1$ is a unit times $D$, so that $u_1$ is a unit as well.
  If $\nu_p(n)$ is odd, then $n-u_1$ is a unit, hence of the form $u_0\lvert x\rvert^2$, and $n=Q_A(x,1)$.
\end{proof}

At a ramified prime $p$ let $p^{e_p}$ be the exact power of $p$ dividing all values of $Q_A$ on $\OO_d^2$.
The values of $Q_A$ generate the same ideal of $\ZZ$ as $a$, $c$ and the traces $\Tr(Bz)$ with $z\in\OO_d$.

\begin{lemma}[Ramified primes]\label{lem:ram}
  Let $p$ be ramified in $\QQ(\sqrt{-d})$.
  \begin{enumerate}
    \item
      If $Q_A$ takes a value $p^{e_p}u$ with $u$ coprime to $p$, then every $n=p^{e_p}n'$ with $n'/u$ a square
      in $\ZZ_p$ is represented at $p$.
      For $n'$ coprime to $p$ the condition is that $\kron{n'}{p}=\kron{u}{p}$ for odd $p$, and that $n'\equiv
      u\bmod8$ for $p=2$.
    \item
      If $p$ is odd, then $e_p\leq1$.
      If $e_p=1$, then $p$ divides $D$ exactly once, and every integer divisible by $p$ is represented at $p$.
    \item
      If $p=2$, then $e_2\leq1$ for odd $d$ and $e_2\leq2$ for even $d$.
      If $d$ is even and $e_2=2$, then every integer divisible by $4$ is represented at $2$.
  \end{enumerate}
\end{lemma}
\begin{proof}
  (1) If $n'/u=s^2$ and $Q_A(\zeta)=p^{e_p}u$, then $Q_A(s\zeta)=n$.

  For (2) and (3) let $\mathfrak p$ be the prime of $\OO_d$ above $p$ and $\mathfrak d$ the different.
  Put $e=e_p$ and suppose $e\geq1$.
  Then $p^e$ divides $a$ and $c$, and $B\in p^e\mathfrak d^{-1}$.
  As $A$ is primitive, $B\notin p\OO_d=\mathfrak p^2$.
  The exponent of $\mathfrak p$ in $\mathfrak d$ is $1$ for odd $p$, and for $p=2$ it is $2$ if $d$ is odd and
  $3$ if $d$ is even.
  So $B$ lies in $\mathfrak p^{2e-1}$, $\mathfrak p^{2e-2}$ or $\mathfrak p^{2e-3}$, respectively, and not in
  $\mathfrak p^2$.
  This gives the bounds for $e$, and it shows that $B$ is exactly divisible by $\mathfrak p$ when $p$ is odd
  and $e=1$, and when $d$ is even and $e_2=2$.
  In both of these cases $\lvert B\rvert^2$ is exactly divisible by $p$, while $ac$ is divisible by $p^2$, so
  that $p$ divides $D$ exactly once.

  Let $M$ be the Gram matrix of the bilinear form $(\zeta,\zeta')\mapsto Q_A(\zeta+\zeta')-Q_A(\zeta)-Q_A(\zeta')$ on
  $\OO_d^2\cong\ZZ^4$.
  Its determinant is $\Delta^2D^2$, where $\Delta$ is the discriminant of $\QQ(\sqrt{-d})$.
  In the first case $p$ is odd, $p$ divides $\Delta$ and $D$ exactly once, and so $M/p$ is integral with
  determinant prime to $p$.
  A quadratic form in four variables over $\ZZ_p$, $p$ odd, with unit determinant represents every element of
  $\ZZ_p$.
  Hence $Q_A/p$ represents all of $\ZZ_p$.
  In the second case $\nu_2(\Delta)=3$ and $\nu_2(D)=1$, so that $M/4$ is integral with odd determinant, and
  its diagonal entries $2Q_A(\cdot)/4$ are even.
  Thus $Q_A/4$ is an even unimodular form of rank $4$ over $\ZZ_2$.
  Such a form contains a hyperbolic plane and represents all of $\ZZ_2$.
\end{proof}

A \emph{pattern} $\pi$ assigns to each ramified prime $p$ one of the following: for odd $p$, either $e_p=0$
together with a sign $\epsilon=\pm1$, or $e_p=1$; for $p=2$, either $e_2\in\{0,1\}$ together with a class
$\rho\in\{1,3,5,7\}$, or, if $d$ is even, $e_2=2$.
A primitive form \emph{admits} $\pi$ if its exponents $e_p$ are those of $\pi$ and, wherever a sign or a class
is prescribed, $Q_A$ takes a value $p^{e_p}u$ with $\kron up=\epsilon$, respectively $u\equiv\rho\bmod8$.
Every primitive form admits at least one pattern, by Lemma~\ref{lem:ram}, and the patterns admitted by $A$ and
by $A\cdot\gamma$ are the same.
An integer $n$ \emph{matches} $\pi$ if $\nu_p(n)=e_p$ for every ramified $p$ and $n/p^{e_p}$ has the
prescribed sign or class wherever there is one.
By Lemma~\ref{lem:ram}, if $A$ admits $\pi$ and $n$ matches $\pi$, then $n$ is represented at every ramified
prime.

\subsection{A finite list of values}

Fix a pattern $\pi$.
For a finite set $\Lambda$ of inert primes let $n^*(\pi,\Lambda)$ be the least integer $n\geq1$ that matches
$\pi$ and is not divisible to an odd power by any prime of $\Lambda$, and let $\mathrm{Bad}(\pi,\Lambda)$ be
the set of inert primes dividing $n^*(\pi,\Lambda)$ to an odd power.
Let $k_\pi$ be the product of the odd ramified primes $p$ with $e_p=1$.

\begin{lemma}\label{lem:walk}
  Let $A$ be a primitive form whose surface is closed and embedded, let
  $D=D(A)$, and let $\pi$ be a pattern admitted by $A$. Then there is a
  chain
  $\varnothing=\Lambda_0\subset\Lambda_1\subset\cdots\subset\Lambda_r$
  of sets of inert primes dividing $D$ such that
  $\Lambda_{i+1}=\Lambda_i\cup\{\ell\}$ with
  $\ell\in\mathrm{Bad}(\pi,\Lambda_i)$ for each $i<r$, and such that
  $n=n^*(\pi,\Lambda_r)$ is a value of $Q_A$ on $\OO_d^2$. Moreover
  \begin{equation}\label{eq:node}
    4D\leq n^2,\qquad k_\pi\prod_{\ell\in\Lambda_r}\ell\ \Big|\ D,\qquad
    p^2\nmid D\ \text{ for } p\mid k_\pi .
  \end{equation}
\end{lemma}

\begin{proof}
  Start with $\Lambda_0=\varnothing$.
  Given $\Lambda_i$, all of whose elements divide $D$, either some $\ell\in\mathrm{Bad}(\pi,\Lambda_i)$
  divides $D$, and we add it, or none does, and we stop.
  The process stops because $D$ has finitely many prime factors.
  When it stops, $n=n^*(\pi,\Lambda_r)$ is represented at every ramified prime, as it matches $\pi$, and at
  every unramified prime by Lemma~\ref{lem:unram}: an inert prime dividing $n$ to an odd power does not divide
  $D$.
  By Proposition~\ref{prop:localglobal}, $n$ is a value of $Q_A$, and Corollary~\ref{cor:valuebound} gives
  $4D\leq n^2$.
  The primes of $\Lambda_r$ divide $D$ by construction, and the statements about $k_\pi$ are in
  Lemma~\ref{lem:ram}(2).
\end{proof}

The chains of Lemma~\ref{lem:walk} are paths in a tree: the nodes are the pairs $(\pi,\Lambda)$, and the
children of $(\pi,\Lambda)$ are the $(\pi,\Lambda\cup\{\ell\})$ with $\ell\in\mathrm{Bad}(\pi,\Lambda)$.
Call a node \emph{relevant} if $4k_\pi\prod_{\ell\in\Lambda}\ell\leq n^*(\pi,\Lambda)^2$.
The last node of a chain as in the lemma is relevant, by~\eqref{eq:node}.
Only finitely many nodes are relevant, and the search may be cut off as follows.

\begin{lemma}\label{lem:prune}
  Let $K_\pi=\prod p^{e_p}$ and let $m$ be the product of $8$, if $2$ is
  ramified, and of the odd ramified primes.
  Then $n^*(\pi,\Lambda)<K_\pi m2^{\lvert\Lambda\rvert}$ for every $\Lambda$.
  Consequently, if $(\pi,\Lambda)$ is a node and
  \begin{equation}\label{eq:prune}
    4k_\pi\prod_{\ell\in\Lambda}\ell\cdot\ell_1\cdots\ell_j
    >\bigl(K_\pi m2^{\lvert\Lambda\rvert+j}\bigr)^2
    \qquad\text{for every } j\geq1,
  \end{equation}
  where $\ell_1<\ell_2<\cdots$ are the inert primes not in $\Lambda$, then no proper descendant of
  $(\pi,\Lambda)$ is relevant.
\end{lemma}

\begin{proof}
  The integers matching $\pi$ are the $K_\pi t$ with $t$ in a nonempty union of residue classes modulo $m$.
  Fix such a class $t_0$, with $0<t_0<m$.
  Let $P$ be the product of the primes in $\Lambda$; it is prime to $m$.
  By a theorem of Kanold~\cite{Kanold}, among any $2^{\omega(P)}$ consecutive integers there is one prime to
  $P$.
  Choose $c$ with $mc\equiv t_0\bmod P$, so that $t_0+ms$ is prime to $P$ exactly when $s+c$ is.
  We obtain $0\leq s<2^{\lvert\Lambda\rvert}$ with $t_0+ms$ prime to $P$, and $n^*(\pi,\Lambda)\leq
  K_\pi(t_0+ms)<K_\pi m2^{\lvert\Lambda\rvert}$.
  A proper descendant of $(\pi,\Lambda)$ is a node $(\pi,\Lambda')$ with $\Lambda'\supset\Lambda$ and
  $\lvert\Lambda'\rvert=\lvert\Lambda\rvert+j$, $j\geq1$.
  The product of its primes is at least
  $\prod_{\ell\in\Lambda}\ell\cdot\ell_1\cdots\ell_j$,
  and~\eqref{eq:prune} shows that it is not relevant.
\end{proof}

When $j$ increases by one, the left side of~\eqref{eq:prune} is multiplied by $\ell_{j+1}$ and the right side
by $4$, and $\ell_{j+1}\geq5$ for $j\geq2$.
So~\eqref{eq:prune} holds for every $j$ as soon as it holds for $j=1$ and $j=2$, and it is a finite check.
The search descends from each root $(\pi,\varnothing)$, records the relevant nodes, and does not descend below
a node at which~\eqref{eq:prune} holds.
By Lemmas~\ref{lem:walk} and~\ref{lem:prune} the last node of every chain is recorded.
The result is a finite set $\mathcal N(d)$ of triples $(\pi,\Lambda,n)$ with the following property:
\emph{every primitive form $A$ whose surface is closed and embedded takes a value $n$ for which some
$(\pi,\Lambda,n)\in\mathcal N(d)$ satisfies~\eqref{eq:node} with $D=D(A)$}.

\subsection{A finite list of forms}

\begin{lemma}\label{lem:transitive}
  If $\zeta,\zeta'\in\OO_d^2$ generate the same ideal $I$, then $\zeta'=\gamma\zeta$ for some $\gamma\in\Gamma$.
\end{lemma}

This is analogous to the statement that $\SL_2(\ZZ)$ acts transitively on vectors with a given gcd.

\begin{proof}
  Let $\zeta=(x,y)$.
  As $xI^{-1}+yI^{-1}=II^{-1}=\OO_d$, there are $u,v\in I^{-1}$ with $xv-yu=1$.
  Let $h=\left(\begin{smallmatrix}x&u\\y&v\end{smallmatrix}\right)$, so that $\det h=1$ and
  $h(1,0)^{\mathsf T}=\zeta$.
  Define $h'=\left(\begin{smallmatrix}x'&u'\\y'&v'\end{smallmatrix}\right)$ in the same way from
  $\zeta'=(x',y')$, and put
  \[
    \gamma=h'h^{-1}
    =\begin{pmatrix}x'v-u'y&u'x-x'u\\ y'v-v'y&v'x-y'u\end{pmatrix}.
  \]
  Then $\det\gamma=1$ and $\gamma\zeta=h'(1,0)^{\mathsf T}=\zeta'$.
  Each entry of $\gamma$ is a sum of products of an element of $I$ with an element of $I^{-1}$, and so lies in
  $\OO_d$.
\end{proof}
%% Overcomplicated previous proof that I replaced
% \begin{proof}
%   Let $f,f'\colon\OO_d^2\to I$ be the surjections $(\alpha,\beta)\mapsto\alpha x+\beta y$ attached to
%   $\zeta=(x,y)$ and to $\zeta'$.
%   As $I$ is projective, both split, and their kernels are isomorphic to $I^{-1}$, by the theorem of Steinitz
%   on the structure of projective modules.
%   Hence there is an automorphism $\varphi$ of
%   $\OO_d^2$ with $f'\circ\varphi=f$.
%   Composing $\varphi$ with the automorphism that multiplies $\ker f$ by a unit and is the identity on a
%   complement, we may assume that $\det\varphi=1$.
%   Then $\gamma=(\varphi^{\mathsf T})^{-1}$ has the required property.
% \end{proof}

For every nonzero ideal $I$ of $\OO_d$ fix generators $\zeta_I\in\OO_d^2$ of $I$.
Let $A$ be a primitive form whose surface is closed and embedded, and let $(\pi,\Lambda,n)\in\mathcal N(d)$ be
as at the end of the last subsection, with $n=Q_A(\zeta)$.
Let $I$ be the ideal generated by $\zeta$.
By Corollary~\ref{cor:valuebound} its norm divides $n$, and by Lemma~\ref{lem:transitive} we may replace $A$
by a form $A\cdot\gamma$ with
\begin{equation}\label{eq:chart}
  Q_A(\zeta_I)=n,\qquad 4D(A)\leq\mu(I)n^2 .
\end{equation}
The integral Hermitian matrices $A$ with $Q_A(\zeta_I)=n$ are the points of an affine lattice $A_0+\ZZ K_1+\ZZ
K_2+\ZZ F$.
Here $\zeta_I=(x,y)$, we put $\eta=(\overline y,-\overline x)^{\mathsf T}$, and $F$ is the primitive integral
matrix proportional to $\eta\eta^*=\left(\begin{smallmatrix}\lvert y\rvert^2&-x\overline y\\ -\overline
xy&\lvert x\rvert^2\end{smallmatrix}\right)$.
We have $\det F=0$, and $\langle A,\eta\eta^*\rangle=Q_A(\zeta_I)$ for every $A$.
Hence $\langle A,F\rangle$ is a nonzero constant $-\lambda$ on the affine lattice, the lattice
$\ZZ K_1+\ZZ K_2+\ZZ F$ consists of the integral $X$ with $\langle X,F\rangle=0$, and
$D(A+kF)=D(A)+k\lambda$: on each line $A+\ZZ F$ there is at most one form of a given discriminant.

The elements $g_t$ of
Lemma~\ref{lem:parabolic} with $t\in I^{-2}$ fix $\zeta_I$. They
therefore act on the affine lattice, preserving $D$. We claim that they
permute the lines $A+\ZZ F$ by translations through a sublattice $T$ of
finite index in $\ZZ^2$, the coordinates being those of $K_1$ and
$K_2$. We have $g_t=1+t\zeta_I\eta^*$, so that for every Hermitian $A$
\[
  A\cdot g_t-A=t(A\zeta_I)\eta^*+\overline t\,\eta(\zeta_I^*A)
  +\lvert t\rvert^2Q_A(\zeta_I)\,\eta\eta^*.
\]
The vectors orthogonal to $\zeta_I$ for the standard Hermitian product
are the multiples of $\eta$. If $X$ is Hermitian with
$Q_X(\zeta_I)=0$, then $X\zeta_I$ is orthogonal to $\zeta_I$, say
$X\zeta_I=\alpha\eta$, and the formula gives
$X\cdot g_t-X=2\operatorname{Re}(t\alpha)\,\eta\eta^*$, a multiple of
$F$. Thus $g_t$ maps each line $A+\ZZ F$ to a line, by a translation
that does not depend on the line. As $g_tg_s=g_{t+s}$, the translations
form a group $T$, the image of $I^{-2}$ under an additive map. This map
is injective. Indeed, if $Q_A(\zeta_I)=n\ne0$, then $A\zeta_I$ is
$n/\lVert\zeta_I\rVert^2$ times $\zeta_I$ plus a multiple of $\eta$,
and so $A\cdot g_t-A$ is
$(n/\lVert\zeta_I\rVert^2)(t\zeta_I\eta^*+\overline t\,\eta\zeta_I^*)$
plus a multiple of $\eta\eta^*$, which is a multiple of $\eta\eta^*$
only for $t=0$. Hence $T$ has rank $2$, and finite index. It
follows that
$A$ may be moved, by some $g_t$, to a form whose line lies in a fixed
finite set of representatives for $\ZZ^2/T$.

The outcome is a finite list $\mathcal C(d)$: the primitive forms
$A=A_0+iK_1+jK_2+kF$, for all ideals $I$, all $n$ occurring in
$\mathcal N(d)$ with the norm of $I$ dividing $n$, and all $(i,j)$ in
the set of representatives, such that $D(A)$ satisfies~\eqref{eq:chart}
and~\eqref{eq:node} for some $(\pi,\Lambda,n)\in\mathcal N(d)$, and
$D(A)$ is not of the form $\alpha^2+d\beta^2$, as Lemma~\ref{lem:closedform} requires of a closed surface.
We have proved:

\begin{proposition}\label{prop:candidates9}
  Every primitive form whose surface is closed and embedded is of the form $A\cdot\gamma$ with 
  $A\in\mathcal C(d)$ and $\gamma\in\Gamma$.
\end{proposition}

\subsection{Computational Verification}

\begin{theorem}\label{thm:nonexistence}
  Let $d\in\nosurface$, $d\ne1,3$. For every $A\in\mathcal C(d)$ there
  is $\gamma\in\Gamma$ with
  $\lvert\langle A,A\cdot\gamma\rangle\rvert<2D(A)$. Consequently
  $\Omega_d$ contains no closed embedded totally geodesic surface.
\end{theorem}

\begin{proof}
  The second assertion follows from the first by
  Lemma~\ref{lem:primitiveform}, Proposition~\ref{prop:candidates9} and
  Lemma~\ref{lem:crossing}, as embeddedness is a property of the
  $\Gamma$-orbit of $A$.

  For the first, we execute a computation.
  For each $d$ a program determines $\mathcal N(d)$ and $\mathcal C(d)$ as described above, and then searches
  for $\gamma$: first among the elements $g_1$ of Lemma~\ref{lem:parabolic} attached to vectors
  $\zeta\in\OO_d^2$ (that is, with $t=1$), for which the condition is $0<Q_A(\zeta)^2<4D(A)$, and, for the few
  forms that remain, by a search of the orbit of $A$ under $\Gamma$.
  The number of forms in $\mathcal C(d)$ is given in
  Table~\ref{tab:classes}. For every one of them a suitable $\gamma$
  was found. For each form the certificate is stored: the vector
  $\zeta$ in the first case, from which $g_1$ is rebuilt, and the
  matrix $\gamma$ in the second.
  We also verified each certificate with exact integer arithmetic, using the separate program
  \texttt{classify/independent/verify\_certs.py}, which shares no code with the search.

  The programs are described and linked to in Appendix~\ref{sec:code}.
  For any individual $d$, the program takes only a couple of minutes on an Apple M4 Max.
\end{proof}

\begin{table}[ht]
\centering
\small
\begin{tabular}{@{}rr@{\qquad}rr@{\qquad}rr@{\qquad}rr@{}}
\toprule
$d$ & forms & $d$ & forms & $d$ & forms & $d$ & forms\\
\midrule
2 & \numprint{3370} & 31 & \numprint{172} & 87 & \numprint{4215} & 215 & \numprint{12328}\\
5 & \numprint{224512} & 35 & \numprint{2921} & 95 & \numprint{3880} & 231 & \numprint{139131}\\
6 & \numprint{102634} & 39 & \numprint{1597} & 111 & \numprint{5931} & 239 & \numprint{5343}\\
7 & \numprint{40} & 41 & \numprint{1633953} & 119 & \numprint{4413} & 287 & \numprint{26259}\\
11 & \numprint{85} & 47 & \numprint{202} & 131 & \numprint{2552} & 311 & \numprint{9177}\\
14 & \numprint{416548} & 51 & \numprint{11649} & 143 & \numprint{5452} & 359 & \numprint{12650}\\
15 & \numprint{539} & 55 & \numprint{2403} & 159 & \numprint{11207} & 479 & \numprint{22718}\\
17 & \numprint{697072} & 59 & \numprint{536} & 167 & \numprint{2622} & 551 & \numprint{52256}\\
19 & \numprint{186} & 71 & \numprint{412} & 191 & \numprint{3324} & 671 & \numprint{82335}\\
23 & \numprint{40} & 79 & \numprint{631} & & & 719 & \numprint{53352}\\
\bottomrule
\end{tabular}
\caption{The number of forms in $\mathcal C(d)$. Each of them has a
translate that crosses it.}\label{tab:classes}
\end{table}

Our code can be run for any individual $d$.
For $d=10$, $21$, $26$ and $34$ it leaves exactly the forms to which Proposition~\ref{prop:content} applies,
with the discriminants of Table~\ref{tab:content}.

\begin{remark}
  We comment briefly on the extent to which this computation is verifiable without redoing the whole
  computation.
  We provide the crossing elements $\gamma$ as certificates, and one can use these to determine that each
  form in $\mathcal{C}(d)$ doesn't correspond to a closed embedded totally geodesic surface.

  But it is not so easy to verify that $\mathcal{C}(d)$ is correctly computed.
  To that end, we have implemented the identification of $\mathcal{C}(d)$ in two independent programs and we
  note that they agree.
  Both are available in Appendix~\ref{sec:code}.
\end{remark}

\section{Completing the Proof of the Main Theorem}\label{sec:direct}

To complete the proof of Theorem~\ref{thm:main}, we start with Theorem~\ref{thm:arithmetic}.
The existence of a closed embedded orientable surface for $d\notin\nosurface$ follows by
Lemma~\ref{lem:roots}, as every witness gives a surface, and by Corollary~\ref{cor:four}, which is proved in
Section~\ref{ssec:surfaces_no_witnesses}.
And the non-existence for $d\in\nosurface$ was the focus of Section~\ref{sec:nonexistence}.

\subsection{Extended remark on differences from Jung and Reid}\label{ssec:jr}

The appendix of~\cite{JR} identifies a list $\mathcal{E}$ of $89$ values for which a direct computer search
did not find a witness.
All $45$ elements of $\exceptions$ belong to $\mathcal E$.

The other $44$ elements admit witnesses.
We suspect that their search restricted to $t$ coprime to the odd part of $d$.
We give explicit witnesses for each of these $44$ elements in Table~\ref{tab:jr}.
For example, take $d=30$, $m_0=6$ and $c=1$ in Proposition~\ref{prop:jr54}.
Then
\[
   t=6^2-30=6<30/4,\qquad
   (-30,6)_3=\kron{10\cdot2}{3}=-1
\]
by Lemma~\ref{lemma:odd_ramified}.
(Here $t$ is not coprime to $d$; in fact $6$ is the only witness for $d=30$).

The four values $\{ 10, 21, 26, 34 \}$ don't have witnesses but do have a surface.
This was initially surprising to us.
We suspect that the confusion comes in the application of a theorem of Vulakh~\cite[Theorem 8]{Vulakh}
in~\cite[Theorem 6.3]{JR}, where Vulakh uses a parametrization normalized by the square root of the
discriminant of the field (and thus when $d \not \equiv 3 \bmod 4$, there is a missing factor of
$2$).

\begin{table}[htb]
\centering
\small
\begin{tabular}{@{}rrrrcrrrr@{}}
\toprule
$d$ & $t$ & $m_0$ & $p$ && $d$ & $t$ & $m_0$ & $p$\\
\midrule
    30 & 6 & 6 & 3 && 935 & 55 & 440 & 5 \\
    33 & 3 & 6 & 3 && 951 & 39 & 408 & 3 \\
    42 & 7 & 7 & 7 && 959 & 119 & 427 & 7 \\
    66 & 15 & 9 & 3 && 1055 & 65 & 320 & 5 \\
    69 & 3 & 30 & 3 && 1095 & 75 & 105 & 3 \\
    105 & 15 & 15 & 5 && 1119 & 51 & 303 & 3 \\
    183 & 15 & 36 & 3 && 1239 & 21 & 504 & 3 \\
    195 & 10 & 20 & 5 && 1335 & 45 & 210 & 3 \\
    255 & 15 & 75 & 3 && 1455 & 66 & 39 & 3 \\
    285 & 19 & 38 & 19 && 1551 & 42 & 300 & 3 \\
    327 & 15 & 48 & 3 && 1599 & 39 & 585 & 3 \\
    335 & 55 & 150 & 5 && 2015 & 95 & 535 & 5 \\
    399 & 42 & 21 & 3 && 2415 & 70 & 70 & 5 \\
    455 & 35 & 140 & 5 && 2679 & 102 & 315 & 3 \\
    471 & 33 & 87 & 3 && 3135 & 45 & 540 & 3 \\
    519 & 21 & 114 & 3 && 3255 & 39 & 387 & 3 \\
    591 & 39 & 165 & 3 && 3311 & 133 & 518 & 7 \\
    615 & 45 & 285 & 3 && 3471 & 39 & 156 & 3 \\
    759 & 69 & 138 & 3 && 4199 & 391 & 1717 & 17 \\
    791 & 91 & 280 & 7 && 8151 & 66 & 1650 & 3 \\
    815 & 55 & 50 & 5 && 10335 & 69 & 102 & 3 \\
    831 & 69 & 30 & 3 && 15015 & 114 & 123 & 3\\
\bottomrule
\end{tabular}
\caption{Witnesses for elements in the appendix to Jung and Reid. In each row $0<t<d/4$, $0<m_0<d/2$,
$m_0^2\equiv t\bmod d$, and $(-d,t)_p=-1$.}\label{tab:jr}
\end{table}

\section{Counting Witnesses in Intervals}\label{sec:intervals}

In this section we prove Theorem~\ref{thm:intervals}.
Throughout, $I\subseteq(0,d/4)$ is an interval of length $H=2L$, and $w$, $F_a$ and $M_p$ are as in
Section~\ref{sec:inert}.
We may assume that $I$ is open: there is no difference in $H$ and removing endpoints decreases the sum in
Theorem~\ref{thm:intervals}, whose terms are nonnegative.

For the existence theorem we needed one small prime.
To get a lower bound that captures linearly many surfaces, we sum the counts $M_p$ of~\eqref{eq:Mpdef} over
many primes.
This raises two questions: can we understand how many nonsplit primes contribute, and how often does the same
$t$ contribute?
Lemma~\ref{lem:primes} answers the first question.
For the second, we consider cases when most of the mass comes from large primes (in which case each $t$ can't
have too many different large prime factors) or from small primes (in which case the probabilities that $p
\mid t$ behave like random independent events and can be controlled through moments).

\begin{lemma}\label{lem:overlap}
  Let $d\equiv7\bmod8$ be squarefree, and let $\chi$ and $P$ be as in Lemma~\ref{lem:primes}.
  Let $y=d^\theta$ with $0<\theta<1$, and suppose that $P(y)\geq2\sigma>0$.
  Suppose also that $F_a\leq2L/a$ for every integer $1\leq a\leq y$, and that $M_p\geq L/(4p)$ for each prime
  $p\leq y$ with $\chi(p)\ne1$.
  Then
  \[
    \sum_{t\in I\cap\mathcal D(d)} f(t)
    \ \geq\ L\min\left(\frac{\theta\sigma}{8},
                        \frac{\sigma}{32(1+\sigma)}\right).
  \]
\end{lemma}

\begin{proof}
  Write $\mu(t)=w(t)f(t)$, and $\mu(A)=\sum_{t\in A}\mu(t)$ for a set $A$ of integers.
  For each prime $p\leq y$ with $\chi(p)\ne1$ let $A_p$ be the set of $t\in I\cap\ZZ$ with $\nu_p(t)=1$ and
  $(-d,t)_p=-1$.
  Thus $\mu(A_p)=M_p$.
  Every $t\in A_p$ with $\mu(t)>0$ is a witness: it lies in $I\subseteq(0,d/4)$, it is a square modulo $d$ as
  $f(t)>0$, and it is not a norm by Lemma~\ref{lem:hasse}.
  As $0\leq\mu(t)\leq f(t)$, it suffices to bound the $\mu$-measure of the union of the sets $A_p$ from below.

  Suppose first that the primes in $(\sqrt y,y]$ contribute at least $\sigma$ to $P(y)$.
  The sum of $M_p$ over these primes is at least $L\sigma/4$.
  An integer $t<d/4$ has fewer than $2/\theta$ prime factors above $\sqrt y=d^{\theta/2}$, and so lies in
  fewer than $2/\theta$ of these sets $A_p$.
  Hence their union has measure at least $L\sigma\theta/8$, which is the first bound.

  Otherwise put $S=P(\sqrt y)\geq\sigma$, and let $Z(t)$ be the number of primes $p\leq\sqrt y$ with
  $\chi(p)\ne1$ and $t\in A_p$.
  We have
  \[
    \sum_t\mu(t) Z(t)\geq LS/4,\qquad
    \sum_t\mu(t) Z(t)^2\leq 2L(S+S^2).
  \]
  The first is the sum of $M_p\geq L/(4p)$ over these primes.
  For the second, $\sum_t\mu(t)Z(t)^2=\sum_{p,q}\mu(A_p\cap A_q)$.
  For $p\ne q$ the intersection consists of multiples of $pq$ and so has measure at most $F_{pq}\leq2L/(pq)$,
  since $pq\leq y$.
  On the diagonal $\mu(A_p)\leq F_p\leq2L/p$.
  The Cauchy--Schwarz inequality, in the form $(\sum\mu Z)^2\leq(\sum_{Z>0}\mu)(\sum\mu Z^2)$, now gives
  \[
    \sum_{Z(t)>0}\mu(t)\geq \frac{LS}{32(1+S)}
      \geq\frac{L\sigma}{32(1+\sigma)},
  \]
  as $S/(1+S)$ is increasing in $S$.
\end{proof}

\begin{proof}[Proof of Theorem~\ref{thm:intervals}]
  Let $d\geq10^{100}$ and $H=2L\geq d^{0.99}$.
  By~\eqref{eq:Kdcrude}, $B_d<2.03d^{0.6}$.
  If $d\not\equiv7\bmod8$, pick $s\in\mathcal S(d)$.
  Every $t\equiv2s\bmod16$ in $I$ with $f(t)>0$ is a witness, and by~\eqref{eq:dyadic} the sum of $w(t)f(t)$
  over these $t$ is at least $L/16-B_d>L/5000=H/10000$.

  Otherwise take $X=6\sqrt d$ and $y=d^{0.36}$ in~\eqref{eq:P}.
  As in the proof of Corollary~\ref{cor:smallprime}, the left side exceeds $0.416$.
  The logarithmic term is at most
  \[
    \log\left(\frac{1/2+\log(12)/(100\log10)}{0.36}\right)<0.351
  \]
  and the last two terms together are less than $0.015$; these bounds were evaluated at $d=10^{100}$, and the
  terms decrease as $d$ grows.
  Thus $P(y)>0.04$.
  Also $L/y\geq d^{0.63}/2\geq13B_d$.
  Hence $F_a\leq L/a+B_d\leq2L/a$ for $a\leq y$ by~\eqref{eq:Fa}, and $M_p\geq L/(4p)$ for the primes $p\leq
  y$ with $\chi(p)\ne1$ by Corollary~\ref{cor:Mp}.
  We may therefore apply Lemma~\ref{lem:overlap} with $\sigma=0.02$ and $\theta=0.36$ to obtain
  \[
    \sum_{t\in I\cap\mathcal D(d)} f(t) \geq 0.0006L = 0.0003H > H / 10000. \qedhere
  \]
\end{proof}

\section{Doubly Focused Enumeration and Pseudosquares}\label{sec:doubly}

In this section we describe an efficient computational sieve that powers the direct verification
in part 2 of Proposition~\ref{prop:computation}, which gave the alternate proof of Theorem~\ref{thm:middle}.
This technique is well-suited to computing pseudosquares, and we use it to confirm the pseudosquare
$L_{373}$ and to compute $L_{379}$, $L_{383}$ and $L_{389}$.

\begin{remark}
  This section is not needed by other results in the paper, except for the alternate proof of
  Theorem~\ref{thm:middle}.
  We began the computation described here when our analytic bounds were of worse quality and we \emph{thought}
  that efficient, direct verification would be necessary.
\end{remark}

\subsection{Description of the method}

Suppose that for each odd prime $r \leq Y$ we are given a set of permitted residue classes modulo $r$,
together with a set of permitted classes modulo $8$.
An integer $n$ is a \emph{survivor} at depth $Y$ if it lies in a permitted class modulo $8$ and modulo each
odd prime $r\leq Y$.
The problem is to list every survivor in a given interval $[Z_1,Z_2)$. We use two instances.
\begin{itemize}
  \item In Proposition~\ref{prop:computation} the permitted classes are the $n \bmod 8\in\{1,2,3,5,6,7\}$ and
    the $n\bmod r$ with $\kron{-n}{r}\ne-1$, at depth $409$.
    A squarefree $d$ that is not a survivor has an odd prime $r\leq409$ with $\kron{-d}{r}=-1$.
  \item For pseudosquares the permitted classes are $n\equiv1\bmod8$
    and the $n \bmod r$ with $\kron{n}{r}=1$, at depth $373$ (the current record pseudosquare).
    Perfect squares coprime to the primes up to $Y$ are survivors and are discarded.
\end{itemize}
Survivors are rare: their density is the product of the proportions of permitted classes, which for the first
instance at depth $409$ is about $5.4\times10^{-24}$.
Sieving directly over an interval of length $H$ costs time proportional to $H$, which is too expensive for
large $H$.

Bernstein~\cite{Bernstein} had the idea to write candidates as
\begin{equation}\label{eq:dfe}
  n = k m_1 - j m_2,\qquad 0\leq j<m_1,
\end{equation}
where $m_1$ is $8$ times a product of odd primes up to $Y$, $m_2$ is a product of other odd primes up to $Y$,
and $m_1$ and $m_2$ are of roughly equal size.
Thus $m_1$ and $m_2$ are coprime and every integer $n$ has exactly one representation of this form: $j$ is
determined by $j\equiv-nm_2^{-1}\bmod m_1$, and then $k=(n+jm_2)/m_1$.
For a prime $r\mid m_2$ we have $n\equiv km_1\bmod r$, so that the conditions at the primes dividing $m_2$ are
conditions on $k$.
Similarly, for $r\mid m_1$ we have $n\equiv-jm_2\bmod r$, and the conditions at the odd primes dividing $m_1$
and the condition modulo $8$ are conditions on $j$ alone.
The effect is that we can impose congruence conditions on $n$ by imposing congruence conditions on two smaller
integers $k$ and $j$, morally each of size $\sqrt{n}$.

An integer $n\in[Z_1,Z_2)$ has
\begin{equation}\label{eq:krange}
  \frac{Z_1}{m_1}\leq k<\frac{Z_2+(m_1-1)m_2}{m_1}.
\end{equation}
One lists the set $A$ of admissible $k$ in this range, in increasing order, and the set $B$ of admissible $j$
in $[0,m_1)$.
Each list is produced by a wheel: the admissible residues modulo the product of a few of the smaller primes
are built by the Chinese remainder theorem and stepped through the range.
The remaining primes are checked individually (by a table lookup).
For each $j\in B$ the integers $n\in[Z_1,Z_2)$ of the form~\eqref{eq:dfe} correspond to the $k\in A$ with
\[
  \frac{Z_1+jm_2}{m_1}\leq k<\frac{Z_2+jm_2}{m_1}.
\]
These $k$ form a contiguous run of the sorted list $A$, which is
located by binary search.
Each pair $(k,j)$ so obtained yields an integer $n$ that satisfies the conditions at all primes dividing $m_1
m_2$, and $n$ is then tested at the remaining primes $r \leq Y$.
As every $n\in[Z_1,Z_2)$ has exactly one representation~\eqref{eq:dfe}, with $k$ in the
range~\eqref{eq:krange}, each survivor in $[Z_1,Z_2)$ is found exactly once.

Once the lists are made, the pairing takes $O(\#B\log\#A+M)$ operations, where $M$ is the number of pairs,
before the tests at the remaining primes.
The number of pairs is approximately $(Z_2-Z_1) \delta_1 \delta_2$, where $\delta_i$ is the density of the
conditions imposed through $m_i$, including the condition modulo $8$ for $i=1$.
Using more primes in $m_1m_2$ reduces the number of pairs but lengthens the two lists.
The range~\eqref{eq:krange} of $k$ is divided into consecutive blocks of equal length, which are processed
independently and can be run on different machines.

\subsection{Implementation Overview}

In short, we do not introduce any significant shortcuts or optimizations.
We use an efficient, simple implementation of doubly-focused enumeration.

The program \texttt{dfe}, linked in Appendix~\ref{sec:code}, is about five hundred lines of C.
Integer arithmetic is sufficient and we can use $128$ bit integers in our range (with $k$ and $j$ each in $64$
bits).
We require $m_1$ and $m_2$ to be below $2^{62}$ in order to keep every intermediate value below $2^{127}$.
(The program throws an error if one of these bounds is violated).
One invocation handles one block of the range~\eqref{eq:krange} of $k$.
It builds the list $A$ for that block and the list $B$ of those $j$ that can be paired with it, and tests
each pair at the primes $r \leq Y$ not dividing $m_1 m_2$ by table lookup.
The residues of $n$ modulo these primes are obtained from those of $k$ and $j$ by Barrett reduction, which
replaces a division by a multiplication.

For each block the program prints the survivors it finds and two lines that describe what it did.
The second of these, the \emph{digest} of the block, records the arguments, the range of $k$ of the block,
the number of admissible $k$ and of admissible $j$ examined together with their sums modulo $2^{64}$, the
number of pairs $(k, j)$ tested together with the sum modulo $2^{64}$ of the corresponding integers $n$, and
the number of survivors.
The pairs of a block are exactly the integers $n \in [Z_1, Z_2)$ that satisfy the conditions modulo $8$ and
at the primes dividing $m_1 m_2$ and whose $k$ lies in the block.
Hence the number of pairs and the sum of the $n$, added over all blocks, are the number and the sum of the
integers in $[Z_1, Z_2)$ that satisfy those conditions.
These two totals do not depend on the program, on the choice of $m_1$ and $m_2$, or on the number of blocks.
We provide the digests and code that recomputes any individual block for comparison.

On a single machine, the script \texttt{sweep.py} chooses the number of primes in $m_1 m_2$ and the number
of blocks so that each list $A$ has about $10^7$ entries.
It first makes a control run at depth $29$ on a short initial piece of the interval, where survivors are
plentiful, and continues only if some are found.
It then runs the blocks, and accepts a block only if the program has exited normally and the survivors
written agree in number with what the block logged.
We executed the programs verifying Proposition~\ref{prop:computation} in this way.

We also executed a much larger run for pseudosquares.
We grouped blocks into batches and set each batch as a job on cloud compute.
After all batches completed, we parse the digests and verify complete execution: we check that every block is
present exactly once and with correct parameters, that the range of $k$ in digests is as expected in that
block, that the blocks tile the intended range, that the total survivors agree with the digest survivors, and
that each survivor satisfies the imposed local conditions.
This is how we executed the pseudosquare search described in the next subsection.

\subsection{Pseudosquares}\label{sec:pseudosquares}

For an odd prime $p$, the \emph{pseudosquare} $L_p$ is the least positive integer $n\equiv1\bmod8$ that is not
a perfect square and satisfies $\kron{n}{q}=1$ for every odd prime $q\leq p$.
Pseudosquares give a primality test~\cite{LPW} and have been tabulated by sieving since the work of Lehmer;
Bernstein designed doubly focused enumeration for this purpose.
The two most recent computations are those of Wooding and
Williams~\cite{WW} and of Sorenson~\cite{Sorenson}; we refer to the arXiv version of the latter.
The largest pseudosquare in the literature is
\begin{equation}\label{eq:L373}
  L_{373}=\numprint{4235025223080597503519329}\approx4.24\times10^{24},
\end{equation}
found by Sorenson, whose table also states that $L_{379}>10^{25}$.

We call an integer $n$ a \emph{candidate} if $n\equiv1\bmod8$, $n$ is not a perfect square, and
$\kron{n}{q}=1$ for every odd prime $q\leq379$.
For a candidate $n$ let $p(n)$ be the largest prime $p$ such that $\kron{n}{q}=1$ for every odd prime $q\leq p$.

\begin{proposition}\label{prop:candidates}
  The eight integers $n$ of Table~\ref{tab:candidates} are pseudosquare candidates, having the indicated
  $p(n)$ and primality as stated.
  In particular
  \begin{align*}
    L_{379}\leq L_{383}&\leq\candidate,\\
    L_{389}&\leq\numprint{12299505549823064272744801} .
  \end{align*}
\end{proposition}

\begin{proof}
  As stated, this is an easy, finite computation.
  We provide a simple Python verifier \texttt{checks/candidates.py} in Appendix~\ref{sec:code} that does
  this, which uses the excellent FLINT~\cite{FLINT} for primality verification.
\end{proof}

\begin{table}[ht]
  \centering
  \begin{tabular}{rcc}
    \toprule
    $n$ & $p(n)$ & $n$ prime \\
    \midrule
    \numprint{5109486006063611631270529}  & $383$ & no \\
    \numprint{8023449302136692046829441}  & $379$ & yes \\
    \numprint{8467821952474261028434561}  & $383$ & yes \\
    \numprint{12299505549823064272744801} & $389$ & yes \\
    \numprint{15650149438046685889225369} & $389$ & yes \\
    \numprint{16097006495958886408753441} & $379$ & no \\
    \numprint{19836943388271112639203721} & $379$ & no \\
    \numprint{19849113888816140052681001} & $383$ & no \\
    \bottomrule
  \end{tabular}
  \caption{The candidates below $2 \times 10^{25}$, found by the search of
  Theorem~\ref{thm:pseudosquares}.}\label{tab:candidates}
\end{table}

The assertion that there are no further candidates rests on our complete enumeration.

\begin{theorem}[Pseudosquares]\label{thm:pseudosquares}
  The integer in~\eqref{eq:L373} is $L_{373}$. Moreover
  \begin{align*}
    L_{379} = L_{383} &= \candidate
    \approx 5.11 \times 10^{24},\\
    L_{389}&=\numprint{12299505549823064272744801}
    \approx 1.23 \times 10^{25},
  \end{align*}
  and $L_{397}>2\times10^{25}$.
\end{theorem}

\begin{proof}
  We enumerated the survivors of the pseudosquare conditions at depth $373$ in the interval
  $[0,2\times10^{25})$.
  We organized this as a single enumeration with $23$ primes in $m_1m_2$ and $\numprint{4016195}$ blocks, run
  on distributed compute nodes in $\numprint{4000}$ batches, as described above.
  It took about $\numprint{473000}$ core-hours.

  There are exactly $15$ survivors that are not perfect squares.
  The least of them is $L_{373}$ (cf.~\eqref{eq:L373}).
  We found 6 additional survivors that are quadratic nonresidues mod $379$, namely
  \begin{align*}
    &\numprint{6586770065501328115732201}, &&\numprint{6589097047957795912242601},\\
    &\numprint{17481517627304588904777481}, &&\numprint{17636703033970995334326121},\\
    &\numprint{18649320382441975746314089}, &&\numprint{19515615081184748456895721}.
  \end{align*}
  The remaining 8 are the integers in Table~\ref{tab:candidates}.
\end{proof}

\appendix
\section{Programs and Records}\label{sec:code}

All programs used in this paper, as well as implementation notes and run records, are available
at~\cite{coderepo, datarepo}.
We briefly indicate individual programs referenced in this paper.

\begin{itemize}
  \item \texttt{verify/direct\_search.c} is the search in the proof of Theorem~\ref{thm:direct}.
    It uses integer arithmetic only.
    Its output for $d\leq10^7$ is \texttt{records/direct\_search\_1e7.txt}.
    With the option \texttt{coprime} it restricts the search to $t$ coprime to the odd part of $d$; the output
    for $d\leq10^5$ is \texttt{records/direct\_search\_coprime\_1e5.txt}.

  \item \texttt{verify/verify\_range.c} is the program behind
    part 1 of Proposition~\ref{prop:computation}.
    We use FLINT~\cite{FLINT} and Arb~\cite{Arb} for interval arithmetic.
    Its summary for each block also counts the $d$ for which an inert prime below the approximate threshold
    was found but not accepted.
    It was run on ten blocks covering $[5,10^{12})$.
    Of the $\numprint{607927102271}$ squarefree $d$ in this range, $\numprint{607927019141}$ were settled by
    the first stage, with $\ell\leq179$, and $\numprint{83088}$ by the second, with $t\leq4399$; the remaining
    $42$ are the elements of $\exceptions$ other than $1$, $2$ and $3$.

  \item \texttt{enumerate/dfe.c}, with its driver \texttt{enumerate/sweep.py}, is the enumeration of
    Section~\ref{sec:doubly}.
    The runs supporting part 2 of Proposition~\ref{prop:computation}, on $[10^{11},10^{16})$ and on
    $[10^{16},10^{18})$ at depth $409$, used $16$ and $18$ primes in $m_1m_2$ and $48$ and $\numprint{1599}$
    blocks. (The programs and records call each block a ``shard'').

  \item \texttt{checks/candidates.py} checks Proposition~\ref{prop:candidates} and Table~\ref{tab:candidates}.

  \item \texttt{checks/jung\_reid\_table.py} checks Table~\ref{tab:jr} and the counts of
    Section~\ref{ssec:jr}.

  \item The directory \texttt{classify} contains the programs of
    Section~\ref{sec:nonexistence}.
    This includes several subprograms.
    These write a Hermitian form as $(a,B,c)$ with
    $Q(x,y)=a\lvert x\rvert^2+c\lvert y\rvert^2+\Tr(Bx\overline y)$,
    which is $Q_{\overline A}$ in the notation of this paper; the two
    conventions differ by complex conjugation, which preserves
    everything that is computed.
    \begin{itemize}
      \item \texttt{stage1.py} computes $\mathcal{N}(d)$.
      \item \texttt{stage2.py} computes $\mathcal{C}(d)$.
      \item \texttt{stage3.py} and \texttt{stage3b.py} search for the elements 
        $\gamma$ of Theorem~\ref{thm:nonexistence} and store them.
      \item \texttt{independent/} contains a second implementation of the first two stages, as described at
        the end of \S\ref{sec:nonexistence}.
      \item \texttt{checks/content\_forms.py} verifies Table~\ref{tab:content}.
    \end{itemize}

    \item The directory \texttt{records} contains a report on the runs for Proposition~\ref{prop:computation}.
\end{itemize}

The pseudosquare search of Theorem~\ref{thm:pseudosquares} was executed over a distributed network of
heterogeneous compute nodes.

\section*{Acknowledgements}

We want to thank Junehyuk Jung for his support and encouragement.
This project began when JJ first asked DLD for ideas on using computational resources to complete the
classification begun in~\cite{JR} several years ago.
We also want to thank Andy Booker, Noam Elkies, and Drew Sutherland for helpful discussion surrounding
sharpening Burgess-type bounds and applications to inert primes (though DLD regrets that this discussion
occurred so long ago that they might have forgotten).

We benefit from the efforts of programmers and mathematicians who write reusable software and programs.
This work uses C and Python, including the libraries FLINT (and Arb and python-flint)~\cite{FLINT, Arb,
python_flint}, NumPy~\cite{numpy}, and SymPy~\cite{sympy} in fundamental ways.

The authors consulted multiple LLMs to help write the code for this project, and for help in the editing and
proofreading stages of this paper.

\printbibliography

\end{document}